\documentclass[11pt,twoside]{article}
\usepackage[a4paper,left=26mm,right=26mm,top=24mm,bottom=25mm,headheight=14pt,headsep=11pt]{geometry}
\usepackage[T1]{fontenc}
\usepackage{lmodern,amsmath,amssymb,amsthm,microtype,fancyhdr,xcolor}
\definecolor{navy}{RGB}{22,66,118}
\usepackage[colorlinks,linkcolor=navy,citecolor=navy,urlcolor=navy,bookmarksnumbered]{hyperref}
\hypersetup{pdftitle={Degree thresholds and the excess over half in the hypercube},pdfsubject={Uniform asymptotics for Huang's induced degree problem},
 pdfkeywords={hypercube, induced subgraph, maximum degree, sensitivity, polynomial moments}}
\newtheorem{theorem}{Theorem}[section]
\newtheorem{proposition}[theorem]{Proposition}
\newtheorem{lemma}[theorem]{Lemma}
\theoremstyle{definition}
\newtheorem{problem}{Problem}
\newcommand{\R}{\mathbb R}
\newcommand{\av}{\operatorname{av}}
\newcommand{\ep}{\varepsilon}
\newcommand{\dd}{\mathrm{d}}
\newcommand{\tr}{\operatorname{tr}}
\newcommand{\FF}{\mathbb F}
\newcommand{\wt}{\operatorname{wt}}
\newcommand{\supp}{\operatorname{supp}}
\newcommand{\one}{\mathbf1}
\newcommand{\bk}[2]{\href{#1}{\textcolor{black}{\textnormal{\mdseries\upshape #2}}}}
\newcommand{\journal}[1]{{\normalfont\mdseries\itshape #1}}
\newcommand{\volnum}[1]{{\normalfont\mdseries\upshape #1}}

\numberwithin{equation}{section}
\allowdisplaybreaks[1]
\begin{document}
\title{\bfseries Degree thresholds and the excess over half\\[2pt] in the hypercube}
\author{Jianbing Liu\thanks{School of Mathematics and Statistics, Beijing Jiaotong University, Beijing 100044, China.
\texttt{jbliu1@bjtu.edu.cn}}, \ \
Hong-Jian Lai\thanks{Department of Mathematics, West Virginia University, Morgantown, WV 26505, USA.
\texttt{hjlai2015@hotmail.com}} ,\ \ 
Yaping Mao\thanks{Academy of Plateau Science and Sustainability,
and School of Mathematics and Statistics, Qinghai Normal University,
Xining, Qinghai 810008, China.
\texttt{yapingmao@outlook.com; myp@qhnu.edu.cn}}, \ \
Gang Yang\thanks{Graduate School of Environment and Information Sciences, Yokohama National University, 79-2 Tokiwadai,
Hodogaya-ku, Yokohama 240-8501, Japan. 
\texttt{gangyang98@outlook.com}}
}
\date{}

\maketitle

\begin{abstract}
For $1\le k\le n$, let $g(n,k)$ be the least $t$ such that every
$t$-vertex induced subgraph of the $n$-dimensional hypercube $Q_n$
has maximum degree at least $k$. Huang [\emph{Ann. Math.} (2)
\textbf{190} (2019), no.~3, 949--955] proved that
$g(n,\lceil\sqrt n\rceil)=2^{n-1}+1$ and asked for the asymptotic
behaviour of $g(n,k)$ for other values of $k$. In this paper, we answer the
question by proving that there is a continuous and nondecreasing function $\rho$ such that 
\[
  0\le \rho\!\left(\frac{k-1}{n}\right)-\frac{g(n,k)-1}{2^n}
  \le \frac{2\ln(2n)}{\sqrt n},
  \qquad (1\le k\le n).
\]
Furthermore, we show that there exists a rational function series which converges to $\rho$ absolutely and uniformly. 
The same function determines the least possible
maximum degree at each fixed vertex density.

In addition, at Huang's threshold $\lceil\sqrt n\rceil$, we show that the
maximum excess over half the cube grows exponentially in $n$.
As a fraction of the cube, this excess tends to zero faster than
any inverse power of $n$. When $n$ is a sufficiently large square,
we determine the exact maximum excess for a class of block
constructions.


\end{abstract}

\section{Introduction}

All graphs in this paper are finite, simple and undirected.
For a graph $G$, let $V(G)$, $E(G)$, $\Delta(G)$ and $\alpha(G)$
denote its vertex set, edge set, maximum degree and independence
number, respectively. For $S\subseteq V(G)$, let $G[S]$ be the
subgraph of $G$ induced by $S$. Define $\Delta(G)=0$ if $V(G)$
is empty. For graph-theoretic notation and terminology not defined
here, we refer the reader to Bondy and Murty~\cite{BM}.

For a positive integer $n$, the \emph{$n$-dimensional hypercube}
$Q_n$ has vertex set $\{0,1\}^n$, with two vertices adjacent if
they differ in exactly one coordinate. We also write $Q_n$ for
its vertex set. For $x\in Q_n$ and $i\in[n]=\{1,\ldots,n\}$, let
$x^i$ be the vertex obtained from $x$ by changing its $i$th
coordinate. We say that the edge $xx^i$ has \emph{direction} $i$.
The \emph{Hamming distance} between two vertices is the number
of coordinates in which they differ. A \emph{face} of $Q_n$ is
obtained by fixing some of the coordinates. The \emph{Hamming
weight} of $x$ is $\wt(x)=\sum_{i=1}^n x_i$, and we write
$\chi(x)=(-1)^{\wt(x)}$. A vertex is \emph{even} or \emph{odd}
according to the parity of its weight.

For $S\subseteq Q_n$, let $S^c=Q_n\setminus S$ and let $\one_S$
denote the indicator of $S$. The \emph{density} of $S$ is $|S|/2^n$.
For $x\in S$, its degree in $Q_n[S]$ is
$d_S(x)=|\{i\in[n]:x^i\in S\}|$. For integers $0\le d\le n$, put
\[
 M(n,d)=\max\bigl\{|S|:S\subseteq Q_n,\ \Delta(Q_n[S])\le d\bigr\}.
\]
Each parity class is an independent set of size $2^{n-1}$, and
the edges in any one direction form a perfect matching. Hence
$\alpha(Q_n)=2^{n-1}$. We call $|S|-2^{n-1}$ the \emph{excess} of $S$
and write
\[
 E(n,d)=M(n,d)-2^{n-1}
\]
for the largest possible excess under the degree bound $d$.

For an integer $1\le k\le n$, let $g(n,k)$ be the least integer
$t$ such that every induced subgraph of $Q_n$ on $t$ vertices
has maximum degree at least $k$. Since deleting vertices cannot
increase the maximum degree,
\begin{equation}\label{eq:g}
 g(n,k)=M(n,k-1)+1=2^{n-1}+E(n,k-1)+1.
\end{equation}

Chung, F\"uredi, Graham and Seymour~\cite{CFGS}
studied the least possible maximum degree of an induced subgraph
of $Q_n$ on $2^{n-1}+1$ vertices. They proved a lower bound of
$(1/2-o(1))\log_2 n$ and constructed such a subgraph with maximum
degree at most $\lceil\sqrt n\rceil$. Huang~\cite{H}
proved that their construction is optimal. Thus
\[
 \min_{\substack{S\subseteq Q_n\\ |S|=2^{n-1}+1}}
 \Delta(Q_n[S])=\lceil\sqrt n\rceil.
\]
Together with results of Gotsman and Linial~\cite{GL} and
Tal~\cite{Tal}, Huang's theorem settled the Sensitivity Conjecture
of Nisan and Szegedy~\cite{NS}.

Put $d_0=\lceil\sqrt n\rceil$. It follows that $E(n,d)=0$ for
$d<d_0$ and $E(n,d)>0$ for $d\ge d_0$. In view of \eqref{eq:g},
we have $g(n,k)=2^{n-1}+1$ for $1\le k\le d_0$. Hong et al.~\cite{HLL} extended Huang's theorem to certain
Cartesian and semistrong products of graphs. Huang asked the
following question.

\begin{problem}[{Huang~\cite{H}}]\label{prob:H}
Determine the asymptotic behaviour of $g(n,k)$ as $n\to\infty$
for $\lceil\sqrt n\rceil<k\le n$.
\end{problem}

A bound on $M(n,d)$ follows by counting the edges between $S$
and $S^c$. If $\Delta(Q_n[S])\le d$, there are at least
$(n-d)|S|$ and at most $n|S^c|$ such edges. Thus
\begin{equation}\label{eq:crossing}
 \frac12\le\frac{M(n,d)}{2^n}\le\frac{1}{2-d/n}.
\end{equation}
We call the upper bound in \eqref{eq:crossing} the
\emph{crossing-edge bound}. A set $S$ with $\Delta(Q_n[S])\le d$
attains this bound if and only if $Q_n[S]$ is $d$-regular and
$S^c$ is independent.

When $d=o(n)$, \eqref{eq:crossing} gives $M(n,d)\sim 2^{n-1}$.
At the threshold $d_0$, a finer question arises. By how much can
the order of an induced subgraph of maximum degree at most $d_0$
exceed $2^{n-1}$?

For a graph $G$ and a positive integer $t\le |V(G)|-\alpha(G)$,
let
\[
 f_t(G)=\min\bigl\{\Delta(G[U]):U\subseteq V(G),\
                 |U|=\alpha(G)+t\bigr\}.
\]
Zeng and Hou~\cite{ZH} attribute
the problem of determining $f_t(G)$ to Huang. Kriloff and
Tolman~\cite{KT} call $f_t(G)$ the
\emph{$t$-sensitivity} of $G$. For the hypercube,
$f_t(Q_n)\le d$ if and only if $t\le E(n,d)$. Hong, Wu and
Xia~\cite{HWX} proved that
\[
 f_t(Q_n)=d_0\qquad
 \text{for }1\le t\le 2^{d_0-\lceil\log_2 d_0\rceil-1}.
\]

Metrebian and Souza~\cite{Met,Souza} studied the inverse problem
of minimizing the maximum degree at a prescribed density. For
$1/2\le p\le1$, write
\[
 D_n(p)=\frac1n\min\bigl\{\Delta(Q_n[S]):S\subseteq Q_n,\
                          |S|=\lceil p2^n\rceil\bigr\}.
\]
Equivalently, $D_n(p)\le d/n$ if and only if $M(n,d)\ge p2^n$.
In particular, \eqref{eq:crossing} gives $D_n(p)\ge 2-1/p$.

Metrebian and Souza~\cite{Met}
proved that $D(p)=\lim_{n\to\infty}D_n(p)$ exists. Since $D$
is nondecreasing, its left limit $D^-(p)=\lim_{u\uparrow p}D(u)$
exists for $1/2<p\le1$. For an integer $h\ge2$, put
\[
 p_h=1-\frac1h,\qquad a_h=2-\frac1{p_h}=1-\frac1{h-1}.
\]
Metrebian and Souza~\cite{Met} proved that $D^-(p_h)=a_h$ for
every $h\ge3$ and that $D(p_h)=a_h$ when $h$ is a power of two.
They also showed that $D(p)\ge\sqrt{(2p-1)/(2p)}>2-1/p$ for
$1/2<p<2/3$.

Metrebian~\cite{Met} asked whether
$D^-(p)=2-1/p$ can hold for $1/2<p<1$ outside the family
$\{p_h:h\ge2\}$. Known equitable partitions of the cube give
an affirmative answer. A partition is \emph{equitable} if any
two vertices in the same cell have equally many neighbours in
each cell~\cite{BKMTV}. For instance, in the partition of $Q_{13}$
obtained from the construction of Fon-Der-Flaass~\cite{FDF}
and described by Krotov~\cite{Krotov}, one cell
$C$ is independent and every vertex outside $C$ has exactly
three neighbours in $C$. This gives $D^-(13/16)=D(13/16)=10/13$.

Define  the rational functions $R_m$ as ratios of two polynomial moments. For $m\ge2$,
put $N=2^m$ and $K_m=4mN$. For $a\in[0,1]$ and
$f,s\in[0,1]^{Q_m}$, define
\begin{equation}\label{eq:poly}
 (T_m f)_x=\frac1m\sum_{y\sim x}f_y,\qquad
 U_m(a;f,s)=\frac1N\sum_{x\in Q_m} f_x
 \left(1-\frac{((T_m f)_x+s_x-a)^2}{4}\right)^{4m^2},
\end{equation}
where $y\sim x$ denotes adjacency in $Q_m$. For integers $j\ge0$,
let
\begin{equation}\label{eq:ratio}
 I_{m,j}(a)=\int_{[0,1]^{2N}}U_m(a;f,s)^j\,\dd f\,\dd s,
 \qquad R_m(a)=\frac{I_{m,K_m+1}(a)}{I_{m,K_m}(a)} .
\end{equation}
These formulas determine $R_m$ independently of $M(n,d)$.

Our first theorem answers Problem~\ref{prob:H} by giving a
uniform asymptotic formula for $g(n,k)$. In particular, the
formula applies when $k$ varies with $n$ and $k/n$ has no limit.

\begin{theorem}\label{th:profile}
There is a continuous nondecreasing function
$\rho:[0,1]\to[1/2,1]$ with $\rho(0)=1/2$ and $\rho(1)=1$ such
that, for all integers $n\ge1$ and $1\le k\le n$,
\begin{equation}\label{eq:uniform}
 0\le \rho\!\left(\frac{k-1}{n}\right)
       -\frac{g(n,k)-1}{2^n}\le \frac{2\ln(2n)}{\sqrt n}.
\end{equation}
The rational functions $R_m$ defined in
\eqref{eq:poly}--\eqref{eq:ratio} below satisfy
\begin{equation}\label{eq:rerror}
 \sup_{0\le a\le1}|R_m(a)-\rho(a)|\le\frac{4\ln(2m)}{\sqrt m}
 \qquad(m\ge2),
\end{equation}
and the series
\begin{equation}\label{eq:series}
 \rho(a)=R_2(a)+\sum_{j=1}^{\infty}
                 \bigl(R_{2^{j+1}}(a)-R_{2^j}(a)\bigr)
\end{equation}
converges absolutely and uniformly on $[0,1]$. For every sequence
of integers $m=m(n)\ge2$ tending to infinity,
\begin{equation}\label{eq:equiv}
 \lim_{n\to\infty}\max_{1\le k\le n}
 \left|\frac{g(n,k)}{2^n R_{m(n)}((k-1)/n)}-1\right|=0 .
\end{equation}
\end{theorem}

For the choice
\begin{equation}\label{eq:slow}
 m(n)=\max\{2,\lfloor\tfrac12\log_2\log_2 n\rfloor\}
 \qquad(n\ge2),
\end{equation}
the coefficient $R_{m(n)}((k-1)/n)$ in \eqref{eq:equiv} can
be evaluated exactly in $n^{o(1)}$ bit operations.

By \eqref{eq:g} and Theorem~\ref{th:profile}, the limiting
density at a prescribed degree bound is
\[
 \lim_{n\to\infty}\frac{M(n,\lfloor na\rfloor)}{2^n}=\rho(a)
 \qquad(0\le a\le1).
\]
If $\rho$ is constant on an interval, several degree bounds
give the same limiting density. The next theorem identifies the
endpoints of each level set of $\rho$ in terms of $D$ and $D^-$.
For each $h\ge3$, we show that the value $a_h$ obtained by
Metrebian and Souza as the density approaches $p_h$ from below
also holds when we require exactly $\lceil p_h2^n\rceil$ vertices.

\begin{theorem}\label{th:inverse}
For each $p\in[1/2,1]$, the set $\{a\in[0,1]:\rho(a)=p\}$ is a
nonempty closed interval $[l_p,r_p]$, and
\begin{equation}\label{eq:inverse}
 D(p)=r_p\quad(1/2\le p\le1),\qquad
 D^-(p)=l_p\quad(1/2<p\le1).
\end{equation}
In particular, $l_{1/2}=r_{1/2}=0$ and $l_1=r_1=1$.

For every integer $h\ge2$, we have $D(p_h)=a_h$ and
\begin{equation}\label{eq:special}
 \rho(a_h)=p_h,\qquad
 \frac{M(n,\lfloor n a_h\rfloor)}{2^n}=p_h+O_h(n^{-1/2}),\qquad
 D_n(p_h)=a_h+O_h\bigl((\ln n/n)^{1/3}\bigr).
\end{equation}
If $h$ is a power of two, both error terms are $O_h(1/n)$ and
vanish whenever $h-1$ divides $n$. The function $\rho$ is not
differentiable at $1/2$.

For every integer $\ell\ge8$ divisible by four, let
$p=1-\ell/2^{\ell-2}$ and $a=2-1/p$. Then
\begin{equation}\label{eq:other}
 \rho(a)=p,\qquad
 \frac{M(n,\lfloor na\rfloor)}{2^n}=p+O_\ell(1/n),\qquad
 D_n(p)=a+O_\ell(1/n).
\end{equation}
There is a positive integer $m_\ell$ such that both error terms
vanish whenever $m_\ell$ divides $n$.
\end{theorem}

Taking $h=3$ in \eqref{eq:special} gives $\rho(1/2)=2/3$. Thus
\[
 g(n,\lfloor n/2\rfloor+1)
   =\bigl(2/3+O(n^{-1/2})\bigr)2^n.
\]
Among all induced subgraphs of $Q_n$ on $\lceil 2^{n+1}/3\rceil$
vertices, the least possible maximum degree is $(1/2+o(1))n$.

The estimates in \eqref{eq:other} also follow from the regular
partitions of Ma, Sun and Yu~\cite{MSY}.
We give an alternative construction in Section~\ref{sec:inverse}.

For $d=o(n)$, the estimate $M(n,d)\sim 2^{n-1}$ gives only
$E(n,d)=o(2^n)$. To measure the excess more precisely, put
\[
 L(n,d)=\ln\frac{2^n}{E(n,d)}\qquad(d_0\le d\le n).
\]
The following theorem determines the leading term of $L(n,d)$
at Huang's threshold $d_0$ and, more generally, whenever
$d\ge d_0$ and $d/\sqrt n\to1$.

\begin{theorem}\label{th:cube}
Let $d$ be an integer with $2\le d\le n$ and $d\ge\sqrt n$.
Put $b=\lceil n/d\rceil$ and $\delta=1-\sqrt n/d$. There are
absolute constants $c,C>0$ such that
\begin{align}
 c\,\frac nd\,\frac{\ln d}{1+\ln(d/\sqrt n)}
 &\le L(n,d)\le b\ln(8b),\label{eq:wide}\\
 d\ln d-C(d\sqrt\delta+\sqrt d)\ln(2d)
 &\le L(n,d)\le b\ln\bigl(2^{1+\lceil\log_2 d\rceil}\bigr).
 \label{eq:main}
\end{align}
In particular, for every fixed $K\ge1$,
\[
 L(n,d)=\Theta_K(\sqrt n\ln n)
 \qquad(\sqrt n\le d\le K\sqrt n).
\]
If $d\ge\sqrt n$ and $d/\sqrt n\to1$, then $L(n,d)\sim d\ln d$.
For $d=\lceil\sqrt n\rceil$,
\begin{equation}\label{eq:first}
 d\log_2 d-O(\sqrt d\log_2 d)
 \ \le\ \log_2\frac{2^n}{E(n,d)}
 \ \le\ d(1+\lceil\log_2 d\rceil).
\end{equation}
\end{theorem}

Thus $E(n,d_0)=2^{n-(1+o(1))d_0\log_2 d_0}$. When $n=d^2$ and
$d$ is a power of two, the upper bound in \eqref{eq:first} is
$d\log_2 d+d$. We now consider a class of sets that includes the
block constructions of Chung et al.~\cite{CFGS} and Hong, Wu
and Xia~\cite{HWX}.

Partition the coordinates of $Q_{d^2}$ into $d$ blocks of size
$d$ and write $x=(x^{(1)},\ldots,x^{(d)})$, where $x^{(i)}\in Q_d$.
For each $i\in[d]$, let $\psi_i:Q_d\to\{0,1\}$, and let
$F:\{0,1\}^d\to\{-1,1\}$. We consider sets of the form
\begin{equation}\label{eq:blockmodel}
 S=\bigl\{x\in Q_{d^2}:
 \chi(x)=F(\psi_1(x^{(1)}),\ldots,\psi_d(x^{(d)}))\bigr\}.
\end{equation}
Each block contributes one bit, and $F$ determines which parity
to retain. We impose the degree bound only on $Q_{d^2}[S]$.

An \emph{open packing} is a set of vertices whose open
neighbourhoods are pairwise disjoint. Let $P_d$ be the maximum
size of an open packing consisting of even vertices of $Q_d$.
Equivalently, $P_d$ is the maximum number of pairwise disjoint
closed balls of radius one in $Q_{d-1}$ for $d\ge2$
\cite{Lauri}. By Kabatiansky and Panchenko~\cite{KP},
$dP_d/2^{d-1}\to1$. We shall use the finite bounds
\begin{equation}\label{eq:P}
 \frac{2^{d-1}}{2^{\lceil\log_2 d\rceil}}
 \le P_d\le\frac{2^{d-1}}d .
\end{equation}

Our final theorem shows that, for $d\ge16$, the construction
using a largest open packing of even vertices in each block
is optimal among all sets of the form \eqref{eq:blockmodel}
with maximum induced degree at most $d$.

\begin{theorem}\label{th:blocks}
For every integer $d\ge16$, the maximum of $|S|-2^{d^2-1}$
over all sets $S$ of the form \eqref{eq:blockmodel} satisfying
$\Delta(Q_{d^2}[S])\le d$ is $P_d^d$. In particular, if $d$
is a power of two, this maximum is $2^{d^2}/(2d)^d$.
\end{theorem}

The rest of the paper is organized as follows.
In Section~\ref{sec:density}, we prove Theorem~\ref{th:profile},
which gives a uniform asymptotic formula for $g(n,k)$.
Section~\ref{sec:inverse} is devoted to the proof of
Theorem~\ref{th:inverse} on the inverse problem.
In Section~\ref{sec:excess}, we prove
Theorems~\ref{th:cube} and~\ref{th:blocks} by estimating the
excess over half the hypercube and determining its exact maximum
for sets of the form \eqref{eq:blockmodel}.
We conclude in Section~\ref{sec:conclusion} with two open problems.

\section{Proof of Theorem~\ref{th:profile}}\label{sec:density}

By \eqref{eq:g}, the asymptotic behaviour of $g(n,k)$ is determined
by the maximum density $2^{-n}M(n,\lfloor na\rfloor)$ at
$a=(k-1)/n$. We introduce an auxiliary function $\sigma$ using
weighted translations on finite binary vector spaces. We show
that both $2^{-n}M(n,\lfloor na\rfloor)$ and the moment ratio
$R_m(a)$ converge uniformly to $\sigma(a)$ on $[0,1]$ as $n$
and $m$ tend to infinity, respectively. To control the error
for small $a$, we first establish bounds on the excess.

We use a coordinate form of Huang's signed adjacency matrix
\cite{H}. A real vector $u$ indexed by the vertices
of the cube is also a function on the cube, with $u_x=u(x)$.
On this space we use the Euclidean inner product
$\langle u,v\rangle=\sum_x u_xv_x$ and write $I$ for the identity
operator. For $i\in[n]$ set
\[
 (A_i u)(x)=(-1)^{x_1+\cdots+x_{i-1}}u(x^i),
 \qquad A=\sum_{i=1}^n A_i .
\]
In the order that lists $x_1=0$ before $x_1=1$ and orders
each half recursively, $A$ has diagonal blocks $A'$ and $-A'$,
where $A'$ is the matrix in dimension $n-1$, and off-diagonal
blocks $I$. This is Huang's recursion for $n\ge2$.

The two ends of an $i$-edge agree before position $i$.
Thus $A_i$ is symmetric, and applying it twice gives $I$.
For $i<j$, flipping $i$
changes the sign in $A_j$, whereas flipping $j$ leaves the sign in
$A_i$ unchanged. Thus $A_iA_j=-A_jA_i$ and
\begin{equation}\label{eq:cliff}
 \left(\sum_i w_i A_i\right)^2=\left(\sum_i w_i^2\right)I
 \qquad(w_i\in\R).
\end{equation}
A \emph{coordinate square} is the four-cycle obtained by varying
two coordinates and fixing all the others. The two length-two
paths between opposite vertices correspond to $A_iA_j$ and
$A_jA_i$. Their sign products are opposite. Thus the product of
the four edge signs on each square is $-1$.

For a matrix $B$ indexed by a vertex set and a subset $U$,
let $B[U]$ denote the principal submatrix obtained by retaining
the rows and columns in $U$. Write $\tr B$ for the sum of the
diagonal entries. All multiplicities below for real symmetric
matrices are dimensions of eigenspaces. A vector is supported on
$S$ if its entries outside $S$ vanish.

We record the dimension argument behind Huang's degree bound
\cite{H} in a form that counts eigenvectors. If a weight $w_i$
is assigned to every edge of direction $i$, the weighted degree
of a vertex is the sum of its incident weights. Mathews
\cite{Mat} proved the lower bound $\|w\|_2$
for the maximum weighted degree on $2^{n-1}+1$ vertices when
$w=(w_1,\ldots,w_n)$ is nonnegative. Here
$\|w\|_2=(\sum_i w_i^2)^{1/2}$. We give the argument below,
since the multiplicity will be important.

\begin{lemma}\label{lem:mom}
Let $w_1,\ldots,w_n$ be nonnegative real numbers, not all zero. Put
$B_w=\sum_i w_iA_i$ and $\lambda=(\sum_iw_i^2)^{1/2}$.
If $|S|=2^{n-1}+e$ with $e>0$, then each of $\lambda$ and
$-\lambda$ is an eigenvalue of $B_w[S]$ of multiplicity at
least $e$. In particular, the maximum weighted degree in $S$
is at least $\lambda$.

For ordinary degrees, $E(n,d)=0$ when $d<\sqrt n$, and for
$1\le d\le n$ one has
\[
 2^{-n}E(n,d)\le\exp(-n/(2d)).
\]
\end{lemma}

\begin{proof}
By \eqref{eq:cliff}, $B_w^2=\lambda^2 I$. As $B_w$ is symmetric
and has trace zero, each sign of $\lambda$ has multiplicity
$2^{n-1}$. Let $W$ be either eigenspace. The conditions
$v_x=0$ for $x\notin S$ impose at most $2^n-|S|$ independent
linear equations on $v\in W$. Their common solution space in
$W$ therefore has dimension at least $2^{n-1}-(2^n-|S|)=e$.
Restriction to $S$ is injective there. In the eigenvector
equations at $x\in S$ all terms outside $S$ vanish, so the
restricted vectors belong to the corresponding eigenspace of
$B_w[S]$. At a coordinate of maximum modulus of a nonzero
eigenvector the triangle inequality gives
\[
 \lambda |v_x|\le\sum_{i:x^i\in S}w_i|v_{x^i}|
              \le |v_x|\sum_{i:x^i\in S}w_i.
\]
With all weights equal to one, this excludes positive excess
for $d<\sqrt n$. A parity class attains zero excess.

For the quantitative estimate, take $S$ attaining $M(n,d)$
and put $B=A[S]$. We may suppose that $E(n,d)>0$. Let $j\ge0$ be an integer. Each diagonal
entry of $B^{2j}$ is the sum of sign products over closed walks
of length $2j$ from the corresponding vertex. A closed walk
ends at its starting vertex and may repeat vertices and edges.
Every such walk in $Q_n[S]$
uses each direction an even number of times. Its steps can be
paired so that paired steps have the same direction. For any
one pairing and starting vertex, there are at most $d$ choices at
the first occurrence of each pair and at most one at its second.
There are $(2j)!/(2^j j!)$ pairings, as follows by ordering the
steps and forgetting both the order of the pairs and the order
inside each pair. Thus
\[
 \tr(B^{2j})\le |S|\,\frac{(2j)!}{2^j j!}\,d^j.
\]
Here we counted each walk at least once and replaced its sign
by one. The empty walk gives the same formula for $j=0$.
Both $\sqrt n$ and $-\sqrt n$ occur in $B$ with multiplicity
at least $E(n,d)$ by the first part. Multiply the trace bound by
$t^{2j}/(2j)!$ for $t\ge0$ and sum over $j\ge0$. The matrix
$\cosh(tB)$ is defined by the series
$\sum_{j\ge0}t^{2j}B^{2j}/(2j)!$. Since $B$ is symmetric,
$\tr\cosh(tB)$ is the sum of $\cosh(t\lambda)$ over the eigenvalues
$\lambda$ of $B$ with multiplicity. Thus
\[
 2E(n,d)\cosh(t\sqrt n)\le\tr\cosh(t B)
                  \le |S|\exp(dt^2/2).
\]
At $t=\sqrt n/d$ we obtain
$E(n,d)e^{n/d}\le |S|e^{n/(2d)}$ from $2\cosh u\ge e^u$.
Division by $2^n e^{n/d}$ and $|S|\le2^n$ give the claim.
\end{proof}

For the lower bound on the excess, we divide the coordinates
into blocks and mark some even vertices in each block. We need
many marks, with a bound on the number visible from one vertex.

\begin{lemma}\label{lem:pack}
For every integer $a\ge1$, one can partition each parity class of $Q_a$
into at most $h_a=2^{\lceil\log_2 a\rceil}$ parts so that no vertex
has two neighbours in the same part. In particular \eqref{eq:P}
holds.
\end{lemma}

\begin{proof}
For powers of two we construct a labelling of $Q_a$ by
$0,\ldots,a-1$ such that the neighbours of each vertex carry all
$a$ labels, each once. For $a=1$ give both vertices label zero.
If labels $L$ work in dimension $a$, give $(x,y)\in Q_{2a}$ the
label
\[
 \left(\chi(x),\,L(x)+L(y)\pmod a\right).
\]
The $a$ changes in $x$ and the $a$ changes in $y$ give opposite
first entries. Within either family the second entries are distinct.
This proves the assertion by doubling, after renaming the $2a$
labels. For general $a$, fix the last $h_a-a$ coordinates of
$Q_{h_a}$ to zero and restrict the labels to that face.
A largest even part has at least $2^{a-1}/h_a$ vertices. Conversely,
the disjoint neighbourhoods of $P_a$ such vertices have total size
$aP_a\le2^{a-1}$.
\end{proof}

The parity rule in the next construction goes back to
Chung et al.~\cite{CFGS}. For one marked class in
each block it is the cube case of the product construction of
Hong, Wu and Xia \cite{HWX}. We count the neighbours
and the two class sizes directly.

\begin{lemma}\label{lem:construct}
Let $d$ be an integer with $\sqrt n\le d\le n$. Set
$b=\lceil n/d\rceil$ and
$r=\lfloor d/b\rfloor$. Partition the $n$ positions into $b$
blocks whose sizes $a_j$ differ by at most one. Then
\[
 \frac{E(n,d)}{2^n}\ge\prod_{j=1}^b\frac{r}{2h_{a_j}}
 \ge \max\{(8b)^{-b},(2h_d)^{-b}\}.
\]
If $n=d^2$, there exists a set of the form \eqref{eq:blockmodel}
with maximum degree at most $d$ and excess $P_d^d$.
\end{lemma}

\begin{proof}
We have $b\le d$ because $n\le d^2$, so $r\ge1$.
Also $\lfloor d/b\rfloor\le\lfloor n/b\rfloor\le a_j
\le\lceil n/b\rceil\le d$. Among the even vertices of block $j$ take the
union $Z_j$ of the $r$ largest parts from Lemma~\ref{lem:pack},
padding with empty parts up to $h_{a_j}$ if necessary.
The mean size of the largest $r$ parts is at least that of all
$h_{a_j}$ parts. Hence $|Z_j|\ge 2^{a_j-1}r/h_{a_j}$. A vertex
has at most one neighbour in each part, and therefore at most
$r$ in $Z_j$.

For a vertex $x$, let $x^{(j)}$ be its restriction to block $j$.
Call this block marked if $x^{(j)}\in Z_j$. Let $f(x)$ be one
if at least one block is marked and zero otherwise.
An edge has equal signs at its two ends under $\chi(x)(1-2f(x))$
exactly when it changes $f$. If $x$ has no marked block, at most $br\le d$ flips
can create a mark. If block $j$ is the only marked block, at
most $a_j\le d$ flips can remove the last mark. If two or more
blocks are marked, a single flip leaves $f$ unchanged.
Both sign classes therefore satisfy the required degree bound.
The sum of $\chi$ over block $j$ is zero and all marks are even,
so the unmarked vertices of that block have parity sum $-|Z_j|$.
The condition $f(x)=0$ holds exactly on the product of the
unmarked sets. Hence
\[
 \sum_x\chi(x)(1-2f(x))=2\sum_{f(x)=0}\chi(x)
                      =2(-1)^b\prod_j|Z_j|.
\]
The two classes have total size $2^n$, so the larger one has
excess $\prod_j|Z_j|$. Since $\sum_j a_j=n$, division by
$2^n$ gives the product in the lemma. Each factor is at least
$1/(2h_d)$ because $r\ge1$ and $h_{a_j}\le h_d$. It is also
at least $1/(8b)$ because $\lfloor d/b\rfloor\ge d/(2b)$
and $h_d<2d$.

If $n=d^2$, we have $b=d$, $a_j=d$ and $r=1$. Take each $Z_j$
to be an even open packing of size $P_d$. The same degree count
applies. In \eqref{eq:blockmodel} take $\psi_j=\one_{Z_j}$ and
$F(y)=(-1)^d(1-2\one_{\{y\ne0\}})$. The sign $(-1)^d$ selects
the larger class in the preceding sum, giving excess $P_d^d$.
\end{proof}

We next allow a coordinate change to act on another cube by
an arbitrary translation. This will let us pass from the
variables in \eqref{eq:poly} to actual sets of vertices.
Let $\FF_2$ be the field with two elements. We write $V_m=\FF_2^m$
for the additive group of binary $m$-tuples, with addition
coordinatewise modulo two. The underlying set is that of $Q_m$.
The distinction is that $Q_m$ comes with its specified edges,
whereas in $V_m$ we may use any translation $x\mapsto x+z$.
In particular $x^i=x+e_i$, where $e_i$ is the $i$th unit vector.
A \emph{weight system} on $V_m$ is a family $w=(w_z)_{z\in V_m}$
of nonnegative real numbers with $\sum_z w_z=1$.
Its support is $\{z:w_z>0\}$. Here the weights are on translations,
including the identity $z=0$. For $0\le a\le1$ put
\begin{equation}\label{eq:rho}
 \sigma_m(a)=\max_{Y,w}
 \left\{\frac{|Y|}{2^m}:
     \sum_{z\in V_m}w_z\one_Y(x+z)\le a\quad(x\in Y)\right\},
 \qquad \sigma(a)=\sup_{m\ge1}\sigma_m(a).
\end{equation}
The maximum ranges over $Y\subseteq V_m$ and weight systems
$w$ on $V_m$. The sum on the left is the \emph{return weight} at $x$,
the total weight of translations that take $x$ back into $Y$.
Only points of $Y$ are subject to the bound. For a given $Y$, these
are finitely many linear constraints on $w$. A maximum exists
since only finitely many cardinalities occur and the empty set
is feasible. For $a<1$
one can equivalently cover $Y$ by translates of its complement
with nonnegative weights of total mass at most $1/(1-a)$, requiring
weight at least one at every point of $Y$. Indeed, divide the
original weights by $1-a$ to get such a cover. Conversely, multiply
the cover weights by $1-a$ and put any unused mass at zero.

We call a pair $(Y,w)$ satisfying the constraints in
\eqref{eq:rho} \emph{feasible at $a$}. For example, for the set
of even vectors the return weight is the total weight of even
translations. A single odd translation of weight one makes this
set feasible at zero.

For a nonempty set $Z\subseteq V_m\setminus\{0\}$, the Cayley
graph with connection set $Z$ joins $x$ to $x+z$ for each $z\in Z$.
With uniform weights on $Z$, the return weight at a point of $Y$
is its induced degree divided by $|Z|$. Alon and Zheng
\cite{AZ} proved that if $|Y|>2^{m-1}$,
the maximum induced degree is at least $\sqrt{|Z|}$. To see why it suffices to consider a spanning set of directions,
let $W$ be the span of $Z$, the set of all sums of elements of
$Z$. If $W\ne V_m$, then $Y$ occupies more than half of some
coset $v+W$, since the cosets partition $V_m$. Translation by
$v$ identifies the graph on that coset with the graph on $W$.
When $Z=\{z_1,\ldots,z_r\}$ spans $V_m$, their map
$x\mapsto\sum_{i=1}^r x_i z_i$ from $Q_r$ to $V_m$ preserves
density on taking inverse images, since every point has
exactly $2^{r-m}$ preimages. In Lemma~\ref{lem:lift} we must choose the translations
to approximate given weights. The list may contain repetitions
or zero and need not span $V_m$.

The quantities $\sigma_m(a)$ are nondecreasing in $m$, since one
may adjoin a free coordinate and keep the new component of each
translation zero. Unit coordinate translations, each of weight
$1/m$, give
\begin{equation}\label{eq:direct}
 \frac{M(m,\lfloor ma\rfloor)}{2^m}\le\sigma_m(a)\le\sigma(a).
\end{equation}
We give the reverse approximation in two steps.

\begin{lemma}\label{lem:thin}
If $0<s\le a\le1$, then $\sigma(s)\ge (s/a)\sigma(a)$.
\end{lemma}

\begin{proof}
Let $(Y,w)$ be feasible at $a$ on $V_m$ and let $B\subseteq V_j$ have
density $u=|B|/2^j\le s/a$. We identify $V_m\times V_j$ with
$V_{m+j}$ by concatenating the coordinates. Take $Y\times B$
and give translation $(z,v)$ weight $w_z/2^j$. At $(x,t)\in Y\times B$
the return weight is
\[
 \sum_{z,v}\frac{w_z}{2^j}\one_Y(x+z)\one_B(t+v)
   = u\sum_z w_z\one_Y(x+z)\le ua\le s.
\]
Here $v\mapsto t+v$ is a bijection. We may take
$|B|=\lfloor 2^j s/a\rfloor$ and let $j$ tend to infinity.
Thus $\sigma(s)\ge (s/a)|Y|/2^m$ for each original pair.
The supremum over all such pairs gives the assertion.
\end{proof}

\begin{lemma}\label{lem:lift}
Let $0<a\le1$ and $y=na\ge2$. Then
\[
 \frac{M(n,\lfloor y\rfloor)}{2^n}
 \ \ge\ \sigma(a)\left(1-\sqrt{\frac{\ln y}{y}}\right)
                         \left(1-y^{-1/2}\right).
\]
\end{lemma}

\begin{proof}
Put $\eta=\sqrt{\ln y/y}$. Since $y\ge2$, we have $0<\eta<1$.
Let $s=(1-\eta)a$ and $t=-\ln(1-\eta)>0$. Fix a pair $(Y,w)$
feasible at $s$ in $V_m$. We need $n$ translations, with repetitions
allowed. Rounding every weight separately could incur an error
depending on $m$. We choose the translations successively, using
a single sum to control the return counts.
For $x\in Y$ let $c_i(x)$ count the indices $j\le i$ with
$x+z_j\in Y$. Start at $c_0(x)=0$ and write
$W_i=\sum_{x\in Y}\exp(t c_i(x))$.
At step $i+1$ choose a translation $z$ minimizing
\[
 \sum_{x\in Y} e^{tc_i(x)}\one_Y(x+z)
\]
over the nonempty finite support of $w$ and set $z_{i+1}=z$.
Denote the minimum by $L_i$. The weights sum to one, so
\[
 L_i\le \sum_{x\in Y}e^{t c_i(x)}
            \sum_z w_z\one_Y(x+z)\le sW_i .
\]
Only the summands counted in $L_i$ acquire a factor $e^t$.
Consequently $W_{i+1}=W_i+(e^t-1)L_i\le (1+s(e^t-1))W_i$.
Since $W_0=|Y|$ and $s(e^t-1)=a\eta$, iteration gives
$W_n\le |Y|\exp(y\eta)$.
Delete those $x\in Y$ with $c_n(x)>y$. Their number is at most
\[
 e^{-ty}W_n\le |Y|\exp\{y(\ln(1-\eta)+\eta)\}
 \le |Y|e^{-y\eta^2/2}=|Y|y^{-1/2},
\]
since $-\ln(1-\eta)-\eta\ge\eta^2/2$ by integration.
Call the remaining set $Y'$.

For an offset $v\in V_m$, take the inverse image
\[
 S_v=\{x\in Q_n:v+\textstyle\sum_{i=1}^n x_i z_i\in Y'\}.
\]
Here $x_i z_i$ is zero or $z_i$ according as $x_i=0$ or $1$.
For $x\in S_v$ write $u=v+\sum_i x_i z_i$. As $-z_i=z_i$
in $V_m$, the image of $x^i$ is $u+z_i$. Thus
\[
 d_{S_v}(x)=\sum_{i=1}^n\one_{Y'}(u+z_i)
       \le c_n(u)\le\lfloor y\rfloor.
\]
The sum counts directions, so coincident translations, including
zero translations, cause no loss. For each fixed $x$ the map
$v\mapsto v+\sum_i x_i z_i$ is a bijection of $V_m$. Hence
$\sum_v|S_v|=2^n|Y'|$, whether or not the $z_i$ span $V_m$.
It follows that
\[
 2^{-n}M(n,\lfloor y\rfloor)\ge\frac{|Y'|}{2^m}
                 \ge (1-y^{-1/2})\frac{|Y|}{2^m}.
\]
The left side is independent of the choice of $m,Y,w$.
We may take the supremum on the right and then apply
Lemma~\ref{lem:thin} to get $\sigma(s)\ge(1-\eta)\sigma(a)$.
\end{proof}

\begin{proposition}\label{prop:approx}
The function $\sigma$ defined by the supremum in \eqref{eq:rho}
is nondecreasing with endpoints $1/2$ and $1$. For $m\ge1$ and
$0\le a\le1$,
\begin{equation}\label{eq:approx}
 0\le \sigma(a)-\sigma_m(a)\le
 \sigma(a)-2^{-m}M(m,\lfloor ma\rfloor)
 \le \frac{2\ln(2m)}{\sqrt m}.
\end{equation}
For $0<a\le1$,
\begin{equation}\label{eq:exp}
 \frac12+(4\lceil1/a\rceil)^{-\lceil1/a\rceil}
 \le\sigma(a)\le
 \min\left\{\frac1{2-a},\frac12+\exp(-1/(2a))\right\}.
\end{equation}
If $0\le a\le b\le1$, then
$\sigma(b)-\sigma(a)\le\sqrt{(b-a)/2}$.
\end{proposition}
\begin{proof}
First fix $a>0$. As $n\to\infty$, both factors multiplying
$\sigma(a)$ in Lemma~\ref{lem:lift} tend to one. Together with
\eqref{eq:direct} this proves $2^{-n}M(n,\lfloor na\rfloor)\to
\sigma(a)$. For $d=\lfloor na\rfloor\ge1$, the crossing-edge bound
and Lemma~\ref{lem:mom} give
\[
 2^{-n}M(n,d)\le\min\{(2-a)^{-1},\,1/2+\exp(-1/(2a))\},
\]
since $d/n\le a$. This proves the upper estimates in
\eqref{eq:exp} on passage to the limit. For the lower estimate put
$b=\lceil1/a\rceil$ and use Lemma~\ref{lem:construct} in dimension
$b^2$ with degree $b$. Since $1/b\le a$ and $2h_b\le4b$,
\eqref{eq:direct} gives the claim.
At $a=0$ a translation of positive weight must send $Y$ into
its complement, so $\sigma(0)\le1/2$. Equality follows by taking
a parity class. The full cube gives $\sigma(1)=1$. Monotonicity follows by
relaxing the constraint in \eqref{eq:rho}.

For $a=0$ both differences in \eqref{eq:approx} vanish by
\eqref{eq:direct} and $M(m,0)=2^{m-1}$. Take $m\ge4$. If $0<a\le1/\ln m$, the parity class and
\eqref{eq:exp} bound the larger difference in \eqref{eq:approx}
by $\exp(-1/(2a))\le m^{-1/2}$. If $a>1/\ln m$, put $y=ma$.
Then $m/\ln m\le y\le m$. The function $x/\ln x$ increases
for $x\ge4$ and $4/\ln4>2$. By
Lemma~\ref{lem:lift} and $1-(1-u)(1-v)\le u+v$ for $u,v\ge0$,
the difference is at most
\[
 \frac{\sqrt{\ln y}+1}{\sqrt y}
 \le\frac{\ln m+\sqrt{\ln m}}{\sqrt m}
 \le\frac{2\ln m}{\sqrt m}.
\]
For $1\le m<4$, the difference is at most $1/2$ and
$2\ln(2m)/\sqrt m\ge 2\ln 2/\sqrt 3>1/2$.

For the last assertion we can suppose $b>0$.
If $a>0$, Lemma~\ref{lem:thin} gives
$\sigma(b)-\sigma(a)\le(1-a/b)\sigma(b)\le(b-a)/b$.
This bound also holds for $a=0$ since $\sigma(b)\le1$.
The crossing-edge bound gives a second estimate. Together they yield
\[
 \sigma(b)-\sigma(a)\le
 \min\{(b-a)/b,\,1/(2-b)-1/2\}
 \le\min\{(b-a)/b,\, b/2\}
 \le\sqrt{(b-a)/2}.
\]
The last step uses the geometric mean of the two bounds.
\end{proof}

We have obtained a uniform estimate for discrete sets. To
compare it with the integrals in \eqref{eq:ratio}, consider a
mass $h_x\in[0,1]$ at a vertex $x$. In $V_m\times V_j$, the
\emph{fibre} over $x$ consists of all $(x,u)$ with $u\in V_j$.
We will select a fraction close to $h_x$ of this fibre and
bound the return weight at each selected point.

\begin{lemma}\label{lem:fibres}
Let $m\ge2$. If $0\le h_x\le1$ on $Q_m$ and $(T_m h)_x\le b$ whenever
$h_x>0$, where $0\le b\le1$, then
$2^{-m}\sum_x h_x\le\sigma(b)$.
\end{lemma}
\begin{proof}
Fix $j\ge1$. For each $x$ choose a subset $B_x$ of $V_j$ of size
$\lfloor2^j h_x\rfloor$. In $V_m\times V_j$ use the set of
all $(x,u)$ with $u\in B_x$. Give each translation $(e_i,v)$,
$i\in[m]$, $v\in V_j$, weight $1/(m2^j)$. At a point $(x,u)$
of the set we have $h_x>0$. For fixed $i$, the variable $u+v$
runs through the whole fibre coordinate exactly once.
The total weight returning to the set equals
\[
 \frac1m\sum_{i=1}^m\frac{|B_{x+e_i}|}{2^j}
 \le (T_m h)_x\le b.
\]
The density is therefore at most $\sigma(b)$ and differs from
the mean of $h$ by less than $2^{-j}$. Let $j$ tend to infinity.
\end{proof}

\pdfbookmark[2]{Proof of Theorem \getrefnumber{th:profile}}{proof.profile}
\begin{proof}[Proof of Theorem~\ref{th:profile}]
Fix $m\ge2$ and $0\le a\le1$. Write $N=2^m$, $K=K_m$,
$U=U_m(a;f,s)$ and $I_j=I_{m,j}(a)$. The residual
$(T_m f)_x+s_x-a$ lies in $[-1,2]$, so $0\le U\le1$.

We first bound $U$ pointwise. Put
\[
 G_x=\left(1-\frac{((T_m f)_x+s_x-a)^2}{4}\right)^{4m^2},
 \qquad h_t(x)=f_x\one_{\{G_x\ge t\}}\quad(0<t\le1).
\]
If $h_t(x)>0$, the base of the power defining $G_x$ lies in
$[0,1]$ and $G_x\ge t$. Thus
\[
 |(T_m f)_x+s_x-a|\le2\sqrt{1-t^{1/(4m^2)}}.
\]
Since $s_x\ge0$ and $0\le h_t\le f\le1$, we obtain
\[
 (T_m h_t)_x\le (T_m f)_x
 \le b_t:=\min\{1,a+2\sqrt{1-t^{1/(4m^2)}}\}.
\]
Lemma~\ref{lem:fibres} requires the bound only at those $x$
for which $h_t(x)>0$. By that lemma and
Proposition~\ref{prop:approx},
\[
 \frac1N\sum_x h_t(x)\le \sigma(b_t)
 \le\sigma(a)+\sqrt{(b_t-a)/2}
 \le\sigma(a)+(1-t^{1/(4m^2)})^{1/4}.
\]
For each $x$, the integral of $h_t(x)$ over $0<t\le1$ is
$f_xG_x$. The sum has only $N$ terms, so its mean integrates
to $U$. For nonnegative integrable $v$ on $[0,1]$, Cauchy--Schwarz
gives $(\int v^{1/4})^4\le(\int v^{1/2})^2\le\int v$.
We conclude that
\begin{equation}\label{eq:upmom}
 U\le \sigma(a)+
 \left(\int_0^1(1-t^{1/(4m^2)})\,\dd t\right)^{1/4}
 =\sigma(a)+(4m^2+1)^{-1/4}.
\end{equation}

For the other direction take $S\subseteq Q_m$ of size
$M(m,\lfloor ma\rfloor)$ meeting the degree bound, and put
$f^0=\one_S$ and $s_x^0=\max\{0,a-(T_m f^0)_x\}$.
On $S$ the residual vanishes at $(f^0,s^0)$. Put $r=m^{-2}$. For each of the $2N$ variables with specified
value $v$ take the interval $[b,b+r]$, where $b=\min\{v,1-r\}$.
It lies in $[0,1]$ and contains $v$. Throughout the resulting
box we have $|f_x-f_x^0|,|s_x-s_x^0|\le r$. Since $T_m$ takes
averages, $|(T_mf)_x-(T_mf^0)_x|\le r$ as well. Thus at any
$x\in S$ the residual has absolute value at most $2r$ and
$f_x\ge1-r$. The other terms in $U$ are nonnegative, so
\[
 U\ge \frac{|S|}{N}(1-r)(1-r^2)^{4m^2}>0 .
\]
The box has volume $r^{2N}>0$. Since $S$ contains at least
$2^{m-1}$ vertices, this proves $I_j>0$ for every $j\ge0$.
Cauchy--Schwarz applied to $U^{(j-1)/2}$ and $U^{(j+1)/2}$
gives $I_j^2\le I_{j-1}I_{j+1}$ for $j\ge1$. The ratios
$I_j/I_{j-1}$ are therefore nondecreasing. Their product for
$1\le j\le K$ equals $I_K$ because $I_0=1$. The next ratio
is at least the geometric mean of those $K$ ratios, so
\[
 R_m(a)\ge I_K^{1/K}
 \ge r^{2N/K}\frac{|S|}{N}(1-r)(1-r^2)^{4m^2}
 \ge\frac{|S|}{N}-\frac{5}{m^2}-\frac{\ln m}{m}.
\]
For the last inequality, $1-r^{2N/K}=1-\exp(-\ln m/m)\le\ln m/m$
and $1-(1-r^2)^{4m^2}\le4m^2r^2=4/m^2$. The loss in a product
of factors from $[0,1]$ is at most the sum of their individual
losses from one.

Multiply \eqref{eq:upmom} by $U^K$ and integrate to obtain
the same upper bound for $R_m(a)$. By Proposition~\ref{prop:approx}
we have $|S|/N\ge\sigma(a)-2\ln(2m)/\sqrt m$. It follows that
\[
 -\frac{2\ln(2m)}{\sqrt m}-\frac5{m^2}-\frac{\ln m}{m}
 \le R_m(a)-\sigma(a)\le(4m^2+1)^{-1/4}.
\]
For $m\ge2$ we have $5/m^{3/2}\le5/(2\sqrt2)<2<\ln 8\le\ln(4m)$.
Here $\ln 2=\int_1^2 x^{-1}\,\dd x>2/3$ by strict convexity.
As $\ln m/\sqrt m\le\ln m$ and $(4m^2+1)^{-1/4}\le m^{-1/2}$,
we obtain
\[
 \sup_{0\le a\le1}|R_m(a)-\sigma(a)|
           \le 4\ln(2m)/\sqrt m .
\]
Each difference in \eqref{eq:series} is bounded in absolute
value by the sum of these errors for $m=2^j$ and $m=2^{j+1}$.
This is $O((j+1)2^{-j/2})$ uniformly in $a$, a summable bound.
The partial sum through index $j$ is $R_{2^{j+1}}$. It converges
uniformly to $\sigma$, which proves $\rho=\sigma$ and
\eqref{eq:rerror}.

By Proposition~\ref{prop:approx} we have the asserted continuity,
monotonicity and endpoint values. Equation~\eqref{eq:g} gives
\eqref{eq:uniform} on taking $a=(k-1)/n$ in \eqref{eq:approx}.
In particular
\begin{equation}\label{eq:finite}
 \left|2^{-n}g(n,k)-R_m((k-1)/n)\right|
 \le 2^{-n}+\frac{2\ln(2n)}{\sqrt n}+\frac{4\ln(2m)}{\sqrt m}.
\end{equation}
The right-hand side tends to zero for every $m=m(n)\to\infty$.
Since $\rho\ge1/2$, \eqref{eq:rerror} gives $R_m\ge1/4$
uniformly for all sufficiently large $m$. After division by
$R_m((k-1)/n)$, the relative error is bounded by four times
the right-hand side of \eqref{eq:finite}, independently of $k$.
This proves \eqref{eq:equiv}.

Finally, we verify the computational bound stated after
\eqref{eq:slow}. For $n$ and $k$ given in binary, we count the
bit operations needed to evaluate the normalized coefficient
$R_m((k-1)/n)$. Write $a=u/n$,
$u=k-1$, $H=4m^2n^2$, and
\[
 L_x=n\sum_{y\sim x} f_y+mn s_x-mu,\qquad
 P=\sum_x f_x(H-L_x^2)^{4m^2}.
\]
Then $U=P/(NH^{4m^2})$. With $K=4mN$, the powers of $P$
through $K+1$ have total degree at most $d_*=(8m^2+1)(K+1)$.
Each has at most $(d_*+1)^{2N}$ monomials. The sum of absolute
coefficients is submultiplicative and is at most
$N(13m^2n^2)^{4m^2}$ for $P$, since the corresponding sum
for $L_x$ is at most $3mn$. A common denominator for integrating
all these monomials is $((d_*+1)!)^{2N}$. In fact the
integral of a monomial of coefficient one is the reciprocal
of a product of $2N$ positive integers, each dividing $(d_*+1)!$.
A polynomial product requires at most $(d_*+1)^{4N}$ pairs of
monomials, each with $2N$ exponents. The powers in the definition
of $P$ and then the powers of $P$ can be formed successively.
Since $d_*=O(m^3N)$, the total cost is at most
$\exp(O(N\ln(Nm)))$ integer operations, on numbers of bit length
\[
 O\big((K+1)(\ln N+m^2\ln(mn))+N d_*\ln(d_*+1)\big).
\]
Indeed the bound on the sum of absolute coefficients of $P$,
raised to the power $K+1$, bounds even the partial sums in
each product. Clearing the common denominator contributes
at most $2N(d_*+1)\log_2(d_*+1)$ further bits. More explicitly,
if $C_j=((d_*+1)!)^{2N}\int_{[0,1]^{2N}}P^j\,\dd f\,\dd s$, then
$C_K$ and $C_{K+1}$ are positive integers and the exact answer is
$C_{K+1}/(NH^{4m^2}C_K)$. For
\eqref{eq:slow}, $N\le\sqrt{\log_2 n}$ for large $n$ and
$N\ln(Nm)=o(\ln n)$. The bit lengths are polynomial in $\ln n$.
Ordinary integer arithmetic therefore gives the asserted
$n^{o(1)}$ bound. To obtain the integer in \eqref{eq:slow}, compare
$\lfloor\log_2 n\rfloor$ with integer powers of four.
\end{proof}

\section{Proof of Theorem~\ref{th:inverse}}\label{sec:inverse}

We first relate the prescribed density $p$ to the endpoints
of the interval $\{a:\rho(a)=p\}$. A set of density $p-o(1)$
may fall short of the required $\lceil p2^n\rceil$ vertices by
an unbounded amount. We therefore construct sets of density
slightly greater than $p$ in finite abelian groups and transfer
them to $Q_n$. We then consider the densities at which the
crossing-edge bound is sharp.

We now allow a finite abelian group $G$, written additively
with identity $0$. Here a flip from zero to one can add $z$ while
a flip from one to zero adds $-z$, which may differ from $z$.
We call weights $w_z\ge0$ with $\sum_{z\in G}w_z=1$
\emph{symmetric} if $w_z=w_{-z}$ for all $z\in G$.
For $Y\subseteq G$ the return weight at $x$ is
$\sum_{z\in G}w_z\one_Y(x+z)$. A pair $(Y,w)$ is feasible at
$a\in[0,1]$ if this weight is at most $a$ for every $x\in Y$.
We require symmetry throughout this section. In a binary vector
space symmetry holds for every choice of weights. We write
$\mathbb Z/b\mathbb Z$ for the additive group of residues modulo
a positive integer $b$. It allows us to work with densities whose
denominators need not be powers of two.

For an abelian group, the argument of Potechin and Tsang
\cite{PT} uses translates of
binary cubes in products of cycles to find a vertex of large
induced degree. Our aim here is to keep the degrees small at
every retained point. We sum over all translates to bound
the number of points that need to be removed.

\begin{lemma}\label{lem:abel}
If $(Y,w)$ is feasible at $a\in[0,1]$ in $G$ with symmetric
weights, then for every $n\ge1$ and every $\tau>0$ there is a
set in $Q_n$ of density at least
\[
 \frac{|Y|}{|G|}\big(1-\exp(-2n\tau^2)\big)
\]
and maximum induced degree at most $n(a+\tau)$.
\end{lemma}
\begin{proof}
Let $\lambda=4\tau$. For $y\in Y$ and $z\in G$ put
\[
 B(y,z)=\frac{e^{\lambda\one_Y(y+z)}+
                   e^{\lambda\one_Y(y-z)}}2.
\]
Since $w_z=w_{-z}$, the two terms have the same weighted sum.
Feasibility gives
\[
 \sum_z w_z B(y,z)
   =1+(e^\lambda-1)\sum_z w_z\one_Y(y+z)\le 1-a+ae^\lambda.
\]
Let $F_0=|Y|$. At step $i$, with $z_1,\ldots,z_{i-1}$ fixed,
choose $z_i$ minimizing
\[
 F_i=\sum_{y\in Y}\prod_{j=1}^i B(y,z_j).
\]
The minimum over $G$ exists and is at most the weighted mean
of the same expression with $z_i=z$ and weights $w_z$.
The preceding products are nonnegative, so
\[
 F_i\le \sum_{y\in Y}\left(\prod_{j<i}B(y,z_j)\right)
                 \sum_z w_z B(y,z)
     \le(1-a+ae^\lambda)F_{i-1}.
\]
It follows that
\[
 F_n\le |Y|(1-a+ae^\lambda)^n
       \le |Y|\exp(n a\lambda+n\lambda^2/8).
\]
For the second inequality, the function $\ln(1-a+ae^t)$
has value zero and derivative $a$ at zero. Its second derivative
is $a(1-a)e^t/(1-a+ae^t)^2\le1/4$, since
$4(1-a)ae^t\le(1-a+ae^t)^2$. Integrate this bound twice
from zero to $\lambda$.

For $v\in G$ put $S_v=\{x:v+\sum_i x_i z_i\in Y\}$ in $Q_n$.
For fixed $x$ the change of variable $y=v+\sum_i x_i z_i$
is a bijection of $G$. A flip at $i$ adds $(-1)^{x_i}z_i$ to $y$,
so the two signs in $B(y,z_i)$ account for the two values of $x_i$.
Thus, with $d_v(x)$ denoting the degree in $Q_n[S_v]$,
\[
 \sum_{v\in G}\sum_{x\in S_v} e^{\lambda d_v(x)}
 =\sum_{y\in Y}\sum_{x\in Q_n}
         \prod_{i=1}^n e^{\lambda\one_Y(y+(-1)^{x_i}z_i)}
 =2^n F_n.
\]
Each bit in the inner sum contributes the factor $2B(y,z_i)$.
The same change of variables gives $\sum_v |S_v|=2^n|Y|$.
Delete in each $S_v$ every vertex with $d_v(x)>n(a+\tau)$.
Each deleted pair $(v,x)$ contributes more than
$e^{\lambda n(a+\tau)}$ to the sum. Thus at most
\[
 2^nF_n e^{-\lambda n(a+\tau)}
 \le 2^n|Y|\exp\{n(\lambda^2/8-\lambda\tau)\}
 =2^n|Y|e^{-2n\tau^2}
\]
pairs are deleted. Divide the remaining count by $|G|$.
Some offset retains at least this many vertices, and deletion
cannot increase any of their degrees.
\end{proof}

The next construction increases the size of a set by one.
An auxiliary coordinate in each block limits the increase
in the return weight.

\begin{lemma}\label{lem:oneextra}
Let $Y$ be a nonempty proper subset of $G$ feasible with
symmetric weights $w$ at $a\in[0,1]$.
For each odd integer $b\ge1$ there is a feasible pair on
$(G\times\mathbb Z/b\mathbb Z)^b$ at $\min\{1,a+1/b\}$
of density
\[
 \frac{|Y|}{|G|}+(b|G|)^{-b}.
\]
\end{lemma}
\begin{proof}
Write the elements of the product as $u=((x_i,r_i))_{i=1}^b$.
Put $L(u)=\sum_i x_i$ and let $H(u)$ be one if no block
$(x_i,r_i)$ is $(0,0)$, and zero otherwise. Choose $y_0\in Y$
and $y_1\in G\setminus Y$, and put
$z=y_1-y_0$. Take
\[
 S=\{u:y_0+L(u)+zH(u)\in Y\}.
\]
Without the term $zH(u)$ the density is $|Y|/|G|$, since
varying $x_1$ alone makes $L(u)$ run once through $G$.
The change in size is
\[
 \sum_u\left(\one_Y(y_1+L(u))-\one_Y(y_0+L(u))\right)
             \prod_{i=1}^b(1-\one_{\{(x_i,r_i)=(0,0)\}}).
\]
In the expansion, a term indexed by $J\subseteq[b]$ fixes
the blocks of $J$ to zero and has sign $(-1)^{|J|}$. If
$J\ne[b]$, choose $i\notin J$. For fixed values of the other
blocks and of $r_i$, each indicator sums to $|Y|$ over $x_i$.
These two sums cancel. For $J=[b]$ the contribution is
$(-1)^b(0-1)=1$. This is a net increase of one point in a
group of order $(b|G|)^b$.

For every $i\in[b]$, $g\in G$ and $r\in\mathbb Z/b\mathbb Z$,
give weight $w_g/b^2$ to the translation adding $(g,r)$ in
block $i$ alone. Add the weights of coincident translations.
The weights are symmetric under $(g,r)\mapsto(-g,-r)$
and sum to one. Fix $u\in S$ and put $y=y_0+L(u)+zH(u)$.
For a translation adding $(g,r)$ in block $i$, the new test is
$y+g\in Y$ unless $H$ changes. Counting all translations by this
unchanged test gives total return weight
$\sum_g w_g\one_Y(y+g)\le a$. It remains to bound the weight
of the exceptional translations.

If $H(u)=1$, for fixed $i,g$ at most one value of $r$ can
produce a zero block. The total weight
changing $H$ is then at most $\sum_{i,g}w_g/b^2=1/b$.
If $H(u)=0$ and at least two blocks vanish, no translation
in the list changes $H$. With a unique zero block, only the
translations in that block can change it. They have total
weight $1/b$. Thus the return weight is at most $a+1/b$ and
in any event at most one.
\end{proof}

\begin{proposition}\label{prop:gain}
Let $Y$ be a nonempty proper subset of $G$ feasible with symmetric
weights $w$ at $0\le a<1$. Put $p=|Y|/|G|$ and suppose $p\ge1/2$. Then
\[
 \rho(c)>p \quad(a<c\le1),\qquad
 D_n(p)\le a+O_{|G|}\big((\ln n/n)^{1/3}\big).
\]
\end{proposition}
\begin{proof}
Write $q=|G|$. For odd $b\ge1$ put $\beta=(bq)^{-b}$. By
Lemmas~\ref{lem:oneextra} and~\ref{lem:abel}, there is a set
in $Q_n$, for every $\tau>0$, of density at least
$(p+\beta)(1-e^{-2n\tau^2})$
and maximum degree at most $n(a+1/b+\tau)$. Fix $a<c\le1$, choose an odd $b$ so large that $1/b<c-a$
and set $\tau=c-a-1/b$. The degree is at most $\lfloor nc\rfloor$.
We have therefore proved
\[
  2^{-n}M(n,\lfloor nc\rfloor)
       \ge(p+\beta)(1-e^{-2n\tau^2}).
\]
Here $G$ and $b$ remain fixed, so $\tau$ and $\beta$ are
positive constants. By Proposition~\ref{prop:approx} and
$\sigma=\rho$, the left side tends to $\rho(c)$ as $n\to\infty$.
Thus $\rho(c)\ge p+\beta>p$.

For the second assertion let $b$ vary with $n$. Take
$\tau=\sqrt{(b\ln(bq)+\ln 2)/(2n)}$, so that
$e^{-2n\tau^2}=\beta/2$. The density is at least
$(p+\beta)(1-\beta/2)\ge p+\beta/2>p$, since $p+\beta\le1$.
Consequently the set contains at least $\lceil p2^n\rceil$
vertices. For $n\ge3$ let $b$ be the smallest odd integer at
least $(n/\ln n)^{1/3}$. Then both $1/b$ and $\tau$ are
$O_q((\ln n/n)^{1/3})$, since $b\ln(bq)=O_q(n^{1/3}(\ln n)^{2/3})$.
\end{proof}

\begin{lemma}\label{lem:dyadic}
Let $(Y,w)$ on $V_\ell$ be feasible at $a\in[0,1]$ with
density $p=1/(2-a)$. Then
\[
 2^{-n}M(n,\lfloor na\rfloor)=p+O_{Y,w}(1/n),\qquad
 D_n(p)=a+O_{Y,w}(1/n).
\]
Both errors vanish if all $nw_z$ are integers.
\end{lemma}
\begin{proof}
The cases $a=0,1$ follow from the independence number and the
full cube. Let $0<a<1$ and put $s=|\supp w|$. For any $n\ge1$,
start with $\lfloor nw_z\rfloor$ copies of each translation $z$.
The shortfall $n-\sum_z\lfloor nw_z\rfloor$ is a nonnegative
integer less than $s$, being the sum of $s$ fractional parts.
Choose as many distinct elements of the support as the shortfall
and add one copy of each. Denote the resulting multiplicities
by $m_z$. For $x\in Y$,
\[
 \sum_z m_z\one_Y(x+z)
   \le n\sum_z w_z\one_Y(x+z)+s\le na+s.
\]
The left side is an integer and is thus at most $\lfloor na\rfloor+s$.
List the translations with these multiplicities as
$z_1,\ldots,z_n$. As in Lemma~\ref{lem:lift}, the sets
$\{x:v+\sum_i x_i z_i\in Y\}$ have mean density $p$ as $v$
ranges over $V_\ell$. Since $z_i=-z_i$, their maximum degrees
are at most $\lfloor na\rfloor+s$. Some offset gives density
at least $p$. This proves the estimate for $D_n$
by the crossing-edge lower bound $D_n(p)\ge 2-1/p=a$.
If every $nw_z$ is integral, the preceding count is at most
$\lfloor na\rfloor$ for every $n$ with this property, so
\[
 p\le 2^{-n}M(n,\lfloor na\rfloor)
 \le\frac{1}{2-\lfloor na\rfloor/n}\le\frac{1}{2-a}=p.
\]
All inequalities are equalities. In particular $na$ must then
be integral, and $D_n(p)=a$.

To enforce the exact degree cap when rounding is needed,
let $u=\min_{w_z>0}m_z$. For fixed $w$,
$u\ge n\min_{w_z>0}w_z-1$, so $u$ grows linearly with $n$.
For sufficiently large $n$ take $H$ to be the largest power of
two at most $u/s$. Then $u/(2s)<H\le u/s$. Let $B$
be a binary vector space of order $H$.
For each $z$ of positive weight, replace its $m_z$ copies by pairs
$(z,v)$ so that each
$v\in B$ occurs at least $s$ times for this $z$.
This is possible since $Hs\le u\le m_z$.
At a point $(x,t)\in Y\times(B\setminus\{0\})$, suppose
$x+z\in Y$ for some $z$ of positive weight. At least $s$
occurrences of $(z,t)$ send the second coordinate to zero,
since $t+t=0$ in $B$. All were counted among the at most
$\lfloor na\rfloor+s$ returns in the first coordinate. Hence
at most $\lfloor na\rfloor$ directions return to the product.
If there is no such $z$, the return count is zero.
As in Lemma~\ref{lem:lift}, the mean density of the inverse
images over all offsets in $V_\ell\times B$ is $p(1-1/H)$.
Every offset respects the degree bound, and at least one
attains this mean or more. Since $1/H<2s/u=O_{Y,w}(1/n)$,
this proves the lower estimate for the density. The crossing-edge upper bound
completes the argument.
\end{proof}

We will apply Lemma~\ref{lem:dyadic} to two types of weights.
The first are rational weights on a quotient space. The second
are equal weights on the directions of an equitably coloured
cube. In the latter case we give a direct construction of the
colouring in Proposition~\ref{prop:MSY}.

For the first construction let $B$ be a nonempty proper subset
of a binary vector space $G$. We seek a nonnegative function $v$
on $G$ with $v(0)=1$ and $\sum_{b\in B}v(x-b)=1$ for every $x$.
Then $h=v-\one_{\{0\}}$ is nonnegative and satisfies
\[
 \sum_{b\in B}h(x-b)=\one_{G\setminus B}(x).
\]
This identity says that translates of $B$, with weights $h$,
\emph{weakly tile} its complement
\cite{KMMS}.
After normalization these weights make the total weight of
translations from a point outside $B$ into $B$ constant.

\begin{lemma}\label{lem:tile}
Let $\ell\ge8$ be divisible by four and put
$p=1-\ell/2^{\ell-2}$ and $a=2-1/p$.
There is a subset of $V_{\ell-2}$ of density $p$ feasible at
$a$ with rational weights.
\end{lemma}
\begin{proof}
Let $G$ be the subspace of even vectors in $V_\ell$ modulo the
line spanned by the all-ones vector. The line lies in this
subspace since $\ell$ is even. Thus $G$ is a binary vector space
of dimension $\ell-2$ and order $q=2^{\ell-2}$. More explicitly,
if $\mathbf j=(1,\ldots,1)$, then $[x]=\{x,x+\mathbf j\}$
for an even vector $x$ and $[x]+[y]=[x+y]$. Consider the set
\[
 B=\{[e_i+e_\ell]:1\le i\le\ell\}.
\]
It contains zero and has $\ell$ elements, since for $i\ne j$
the vector $e_i+e_j$ has weight two and cannot be all ones.
The two representatives of each class have complementary weights.

For even $d$, $0\le d\le\ell$, put
\[
 c_d=(-1)^{d/2}\frac{(d-1)!!\,(\ell-d-1)!!}{(\ell-1)!!}.
\]
For odd $r\ge1$, $r!!$ is the product of all positive odd
integers up to $r$, and $(-1)!!=1$. Since $4$ divides $\ell$,
$c_{\ell-d}=c_d$ and $c_0=c_\ell=1$. The recurrence
\[
 c_{d+2}=-\frac{d+1}{\ell-d-1}\,c_d
 \qquad(d=0,2,\ldots,\ell-2)
\]
has multiplier of modulus less than one for $d\le\ell/2-2$.
By $c_{\ell-d}=c_d$ it follows that
$|c_d|\le|c_2|=1/(\ell-1)$ for $2\le d\le\ell-2$, $d$ even. Set
\[
 v([x])=\frac{1+(\ell-1)c_d}{\ell},
 \qquad d=\wt(x).
\]
This is well defined on the quotient, nonnegative, rational,
and equal to one at zero.

Fix $u\in G$, choose either representative $x$ of $u$ and put
$t=\wt(x+e_\ell)$.
It is odd and lies between $1$ and $\ell-1$. Of the vectors
$x+e_\ell+e_i$, precisely $t$ have weight $t-1$ and the rest
have weight $t+1$. The recurrence gives
$t c_{t-1}+(\ell-t)c_{t+1}=0$. Consequently
\[
 \sum_{b\in B}v(u+b)
 =1+\frac{\ell-1}{\ell}\big(t c_{t-1}+(\ell-t)c_{t+1}\big)=1.
\]
Sum over $u$ to get $\sum_u v(u)=q/\ell$. Since $q>2\ell$
for $\ell\ge8$, the weights
\[
 w_z=\frac{v(z)-\one_{\{z=0\}}}{q/\ell-1}
\]
are nonnegative and have total one. For $u\in G\setminus B$
the zero translation does not enter $B$, so
\[
 \sum_{z\in G}w_z\one_B(u+z)
 =\frac{\sum_{b\in B}v(u+b)}{q/\ell-1}
 =\frac{\ell}{q-\ell}.
\]
Hence $Y=G\setminus B$ has constant return weight
$1-\ell/(q-\ell)=a$ and density $1-\ell/q=p$.
An isomorphism of $G$ with $V_{\ell-2}$ preserves these facts.
\end{proof}

We need two more estimates near the densities $p_h$. The first
counts translates of an internal edge into the complement.
It gives a finite-dimensional form of the bound in
\cite{Met}, retaining both factors $d-1$
and $n-1$. We use both factors in Section~\ref{sec:conclusion}.
The second estimate uses residues modulo $h$ to enforce the
integer degree bound $\lfloor n a_h\rfloor$.

\begin{lemma}\label{lem:pairs}
For $n\ge2$ and $0\le d<n$,
\[
 \frac{M(n,d)}{2^n}\le
 \frac{1}{2\left(1-\dfrac{d(d-1)}{n(n-1)}\right)}.
\]
\end{lemma}
\begin{proof}
Let $S$ attain $M(n,d)$, and denote the numbers of edges inside
$S$ and its complement by $e$ and $f$, respectively.
For an edge $xy$ of $S$ in direction $i$, at most $2d-1$
directions $j$ have at least one of $x^j,y^j$ in $S$, since
direction $i$ is counted at both ends. Thus at least $n-2d+1$
directions send this edge into the complement. Each edge of the
complement has at most $n-1$ preimages, since translation in its
own direction fixes it. Therefore $(n-2d+1)e\le(n-1)f$.
This remains valid when $n-2d+1$ is negative. If $d\ge1$,
the edges between $S$ and $S^c$ cancel on subtracting the
two degree sums, and $2e\le d|S|$. Thus
\[
 n(|S|-2^{n-1})=e-f\le\frac{2(d-1)}{n-1}e
 \le\frac{d(d-1)}{n-1}|S|.
\]
Now divide by $n$ and collect the terms in $|S|$. The factor
$1-d(d-1)/(n(n-1))$ is positive since $d<n$.
For $d=0$ use the independence number.
\end{proof}

\begin{lemma}\label{lem:cyclic}
For every fixed integer $h\ge3$,
\[
 \frac{M(n,\lfloor n a_h\rfloor)}{2^n}\ge1-\frac1h-O_h(n^{-1/2}).
\]
\end{lemma}
\begin{proof}
Write $m=h-1$. We may take $n$ sufficiently large in terms of $h$.
Divide the coordinates into $m$ groups of sizes $n_i$ differing
by at most one. Write $u_i(x)$ for the number of ones in
group $i$. We measure the total imbalance between the two bit
values in the groups by $\omega(x)$, with an additive allowance
of two for rounding. For an offset $v\in\mathbb Z/h\mathbb Z$ put
\[
 c_v(x)=v+\sum_{i=1}^m i u_i(x)\pmod h,\qquad
 \omega(x)=2+\sum_{i=1}^m|2u_i(x)-n_i|.
\]
Index the groups by the nonzero residues and retain only the
vertices of nonzero residue. If $c_v(x)=a\ne0$, flipping a one
in group $a$ subtracts $a$, and flipping a zero in group $-a$
adds $-a$. These are precisely the flips that reach zero.
If $a=-a$, every bit in that group works. Otherwise the number
of flips to zero is
\[
 u_a(x)+n_{-a}-u_{-a}(x)
 \ge \frac{n_a+n_{-a}}{2}-\frac{\omega(x)-2}{2}.
\]
Each group has size at least $\lfloor n/m\rfloor$, so at least
$\lfloor n/m\rfloor-(\omega(x)-2)$ flips lead to zero in either
case. As $\lfloor n a_h\rfloor=n-\lceil n/m\rceil$, the number
of neighbours retained at $x$ is at most
\[
 n-\lfloor n/m\rfloor+\omega(x)-2
       \le\lfloor n a_h\rfloor+\omega(x).
\]
Across an edge exactly one $u_i$ changes by one, so
$|\omega(x)-\omega(y)|\le2$ for adjacent $x,y$.

We next delete a further set of density $O_h(n^{-1/2})$ to
remove this possible excess degree. Let $H$ be the largest power
of two at most $n_1$ and let $B$ be a binary vector space of size
$H$. Since $n_1\ge n/(h-1)-1$ and $H>n_1/2$, we have
$H\ge\sqrt n$ for all sufficiently large $n$ at fixed $h$.
Order the elements of $B$ and denote by $I_t$ the first $t$.
Assign the elements of $B$ bijectively as labels $\lambda_j$ to
$H$ positions of group one. Call these positions distinguished
and give all other positions label zero. With a second
offset $w\in B$ put
\[
 b_w(x)=w+\sum_{j=1}^n x_j\lambda_j,\qquad
 R(x)=\min\{H,\,8\omega(x)+16+2\lceil\sqrt n\rceil\}.
\]
Delete $x$ if $b_w(x)\in I_{R(x)}$. For $b\in B$ let
\[
 J(b,t)=\{j:\ j\text{ is distinguished and }b+\lambda_j\in I_t\}.
\]
Since the distinguished labels run once through $B$, we have
$|J(b,t)|=t$ for $1\le t\le H$. For every power of two $t$
with $\sqrt n\le t\le H$,
require that the bits of $x$ in $J(b_w(x),t)$ include at least
$t/4$ zeros and at least $t/4$ ones. Delete $x$ if any of these
conditions fails.

Consider a surviving vertex $x$. Since $I_H=B$, we must have
$R(x)<H$.
Let $t$ be the largest power of two at most
$8\omega(x)+2\lceil\sqrt n\rceil$. As $t$ exceeds half this number,
$\sqrt n\le t<H$ and $t/4\ge\omega(x)$. At every neighbour $y$,
\[
 R(y)\ge\min\{H,8\omega(x)+2\lceil\sqrt n\rceil\}
       =R(x)-16\ge t .
\]
Put $a=c_v(x)$. In group one the flip of a zero gives residue
$a+1$, and the flip of a one gives $a-1$. These residues cannot
both vanish, since $h\ge3$ does not divide two. Choose
a bit value whose flip preserves a nonzero residue. There are
at least $t/4$ such positions in $J(b_w(x),t)$. They give
distinct neighbours $y=x^j$ counted in the initial degree bound.
Each satisfies $b_w(y)=b_w(x)+\lambda_j\in I_t\subseteq I_{R(y)}$
and was deleted. We have therefore removed at least $\omega(x)$
of the initially counted neighbours.

We count triples $(x,v,w)$ to bound the loss in density.
Of the $2^n hH$ triples, exactly $2^n(h-1)H$ have nonzero
residue. For each $x$, the condition $b_w(x)\in I_{R(x)}$
holds for exactly $R(x)$ values of $w$. Hence this deletion
costs a fraction at most $2^{-n}\sum_x R(x)/H$ of all triples.
For any fixed set $J$ of positions we have
\[
 \sum_{x\in Q_n}\left(\sum_{j\in J}(2x_j-1)\right)^2=2^n|J|.
\]
Indeed, the diagonal terms are one and each cross term cancels
under a flip in one of its two positions. Cauchy--Schwarz in
each group gives $2^{-n}\sum_x\omega(x)\le2+\sum_i\sqrt{n_i}$.
As $H>n_1/2$, the fraction just deleted is $O_h(n^{-1/2})$.

The positions in the last test depend on $x$ through $b_w(x)$.
For each $x$, however, $w\mapsto b_w(x)$ is a bijection of $B$.
We can therefore count pairs $(x,b)$ instead of $(x,w)$.
For fixed $b$ and $t$, the set $J(b,t)$ now consists of $t$
positions independent of $x$. Failure implies that the absolute
value of the inner sum in the square identity exceeds $t/2$.
Hence there are at most $4\cdot2^n/t$ such $x$ for each $b$.
After summing over $b,v$ and dividing by $2^nhH$, the total cost
is at most $\sum_t4/t\le8/\sqrt n$ because consecutive values
of $t$ double. Thus the number of surviving triples divided by
$hH$ is at least $2^n(1-1/h-O_h(n^{-1/2}))$. Some fixed pair
$(v,w)$ retains at least this many vertices.
\end{proof}

The following regular partitions give the example of density
$13/16$ in the introduction and also account for the densities
in \eqref{eq:other}. We use the regular partition result of
Ma, Sun and Yu with multiplier one. The matching and doubling
argument also occurs in the earlier construction of
Fon-Der-Flaass~\cite{FDF}. We give the full argument, starting
with the labelling in Lemma~\ref{lem:pack}.

\begin{proposition}[{Ma, Sun and Yu~\cite{MSY}}]\label{prop:MSY}
Let $r\ge2$ and $s\ge r+\lceil\log_2 r\rceil-1$ be integers
and put $m=2^s-r$. There is an independent set $C$ in $Q_m$
such that every vertex outside $C$ has exactly $r$ neighbours
in $C$.
\end{proposition}

\begin{proof}
Put $s_0=s-r+1$. For $1\le c\le r$ we construct a set $C$
in dimension $k=2^{s_0+c-1}-c$ such that each vertex outside
$C$ has $r$ neighbours in $C$ and each vertex in $C$ has
$r-c$ neighbours there. The assertion follows at $c=r$.

For $c=1$ put $a=2^{s_0}\ge r$. Label the even vertices of
$Q_a$ as in Lemma~\ref{lem:pack}. The $a$ neighbours of every
odd vertex carry distinct labels, so they use all $a$ labels.
Give each $u\in Q_{a-1}$ the label obtained by appending the bit
which makes its weight even. The neighbours of the odd extension
of $u$ project bijectively onto $u$ and its $a-1$ neighbours.
Thus each closed neighbourhood in $Q_{a-1}$ contains every
label once. Let $C$ be the union of any $r$ label classes. Each closed
neighbourhood contains $r$ members of $C$, one of which is the
centre exactly when the centre belongs to $C$. The two degrees
are therefore $r-1$ inside $C$ and $r$ outside. If $a=r$, then
$C$ is the whole cube and the outside condition is vacuous.

Suppose $c<r$. The graph on $C$ is bipartite and regular of
positive degree $r-c$, so it has a perfect matching. To see
this directly, take a largest matching. If it misses a vertex
on one side, start there and follow edges outside the matching
to the other side and matched edges back. An unmatched vertex
reached on the other side would give an alternating path along
which one could enlarge the matching. Indeed a shortest such
path has no repeated vertex, and replacing its matched edges
by its other edges adds one edge. Otherwise every reached vertex
on the other side is matched to a distinct reached vertex on
the starting side other than the initial vertex. Let $X$ and $Y$ be the sets reached on the starting and
opposite sides, respectively. Then $|Y|<|X|$. Every neighbour
of a vertex of $X$ belongs to $Y$, either by a forward step or
because it is the vertex from which a matched edge was followed
back. Thus $(r-c)|X|\le(r-c)|Y|$, a contradiction.
Let $j(u)$ be the direction of the matched edge at
$u\in C$. Its two ends have the same value of $j$.

Write a vertex of $Q_{2k+c-1}$ as $(x,y,z)$, with $x,y\in Q_k$
and $z$ a tuple of $c-1$ bits, empty if $c=1$. All sums in the
next test are modulo two. Put $u=x+y$ and take
\[
 C'=\left\{(x,y,z): u\in C,\quad
       \sum_{i=1}^k x_i+y_{j(u)}+\sum_{\nu=1}^{c-1}z_\nu=0\right\}.
\]
Both a flip of $x_i$ and a flip of $y_i$ replace $u$ by $u^i$.
If $u^i\in C$ and $j(u^i)\ne i$, these two flips have the same
value of $y_{j(u^i)}$ and different values of $\sum_j x_j$.
Exactly one of the two resulting vertices lies in $C'$. If $u\notin C$, this applies to all $r$
neighbours in $C$, as none is matched to $u$. A flip in $z$
leaves $u$ unchanged and cannot help.

Suppose $u\in C$. Among the $r-c$ neighbours of $u$ in $C$,
all but the matched one account for one flip each. In the
matched direction both flips toggle the test, since the index
$j$ stays fixed. Every flip in $z$ also toggles the test.
A point in $C'$ therefore has $r-c-1$ neighbours in $C'$.
A point over $u$ that fails the test has
$(r-c-1)+2+(c-1)=r$ such neighbours. As
$2k+c-1=2^{s_0+c}-(c+1)$, this proves the induction step.
\end{proof}

To see directly how the regular partitions yield equality,
let $C$ and $m$ be as in Proposition~\ref{prop:MSY}.
The count of edges from $C$ to $Y=Q_m\setminus C$ gives
$m|C|=r|Y|$. Thus $p=|Y|/2^m=m/(m+r)$, and uniform weights
on the $m$ unit vectors give return weight $a=1-r/m=2-1/p$
on $Y$. Lemma~\ref{lem:dyadic} gives $D(p)=a$ and attainment
whenever $m$ divides $n$. For $p>1/2$, the inequalities
$2-1/u\le D(u)\le D(p)$ for $1/2\le u<p$ also give
$D^-(p)=a$. For $r=3$ and $s=4$ we obtain $m=13$, $p=13/16$
and $a=10/13$. For $\ell$ as in \eqref{eq:other}, take
$r=\ell/4$ and $s=\ell-4$. Since $\lceil\log_2 r\rceil\le r-1$,
these parameters satisfy the hypotheses of
Proposition~\ref{prop:MSY}. Thus one may take
$m_\ell=2^{\ell-4}-\ell/4$ in \eqref{eq:other}.
This period need not be minimal. For $\ell=8$ it is $14$, but
taking $Y=V_3\setminus\{0\}$ with uniform weights on the seven
nonzero translations gives equality for every multiple of $7$
by Lemma~\ref{lem:dyadic}.

\pdfbookmark[2]{Proof of Theorem \getrefnumber{th:inverse}}{proof.inverse}
\begin{proof}[Proof of Theorem~\ref{th:inverse}]
For $1/2\le p<1$, the level set $\{a\in[0,1]:\rho(a)=p\}$ is
a nonempty closed interval by Theorem~\ref{th:profile}. Denote
its endpoints by $l_p,r_p$, allowing equality. Since
$\rho(1)=1>p$, we have $r_p<1$. We first prove $D_n(p)\ge r_p$
for every $n$. Suppose instead that for some fixed $n$ a set
$S$ of density $p'\ge p$ has $a=\Delta(Q_n[S])/n<r_p$. This set is
proper since $a<1$, and it is nonempty since $p\ge1/2$.
Give the $n$ unit translations of $V_n$ weight $1/n$ each.
Then $S$ is feasible at $a$. Apply Proposition~\ref{prop:gain}
with $G=V_n$, $Y=S$ and $c=r_p$. It gives $\rho(r_p)>p'\ge p$,
contrary to $\rho(r_p)=p$. The group $V_n$ stays fixed in this
application. The dimension tending to infinity in the proof of
Proposition~\ref{prop:gain} is that of a new cube.

For $r_p<c\le1$, we have $\rho(c)>p$. By
Proposition~\ref{prop:approx} and $\sigma=\rho$,
$M(n,\lfloor nc\rfloor)>p2^n$ for all sufficiently large $n$.
An integer larger than $p2^n$ is at least $\lceil p2^n\rceil$,
so $D_n(p)\le\lfloor nc\rfloor/n\le c$ eventually.
We have $r_p\le\liminf_n D_n(p)\le\limsup_n D_n(p)\le c$
for every such $c$, proving $D(p)=r_p$. At $p=1$ the full cube
is forced and $\rho(a)<1$ for $a<1$ by the crossing-edge bound.
Thus $D(1)=1$ and $l_1=r_1=1$.
For $p>1/2$, the right endpoints $r_u$ for $1/2\le u<p$
increase to a limit at most $l_p$ as $u$ increases to $p$.
Continuity gives $\rho(\lim_{u\uparrow p}r_u)=p$, so that
limit is $l_p$. This proves \eqref{eq:inverse}, including the
left limit at $p=1$. At $p=1/2$, \eqref{eq:exp} gives
$l_p=r_p=0$, in agreement with the parity class.

In the cyclic group of order $h$, take all nonzero residues for
$Y$ and put equal weights on nonzero translations. From each
point of $Y$ exactly one such translation leaves $Y$. Thus the
return weight is $a_h$, and Proposition~\ref{prop:gain} gives
the upper bound on $D_n(p_h)$ in \eqref{eq:special}. The edge
bound gives $D_n(p_h)\ge a_h$ and
$2^{-n}M(n,\lfloor n a_h\rfloor)\le p_h$.
Lemma~\ref{lem:cyclic} supplies the lower estimate for $h\ge3$,
and the independence number handles $h=2$. The limit gives
$\rho(a_h)=p_h$. For $h=2^j$ the same nonzero-element
construction works on $V_j$, and Lemma~\ref{lem:dyadic} gives
the sharper assertions. Each of its positive weights equals
$1/(h-1)$, so no rounding is needed when $h-1$ divides $n$.

For \eqref{eq:other}, Lemma~\ref{lem:tile} gives rational
weights feasible at $a$ and density $p=1/(2-a)$. Let $m_\ell$
be any common denominator of those weights. By
Lemma~\ref{lem:dyadic} the two finite-dimensional estimates
hold, with equality for every $n$ divisible by $m_\ell$.
The limit of $2^{-n}M(n,\lfloor na\rfloor)$ is $\rho(a)$
by Proposition~\ref{prop:approx} and $\rho=\sigma$.
Consequently $\rho(a)=p$.

Finally, fix $0\le a<1$ and take $d=\lfloor na\rfloor$ in
Lemma~\ref{lem:pairs}. Then $d<n$ and
$d(d-1)/(n(n-1))\to a^2$. Hence $\rho(a)\le1/(2(1-a^2))$.
At $a=1/2$ both this and the crossing-edge bound equal
$\rho(1/2)=2/3$ by \eqref{eq:special}. The derivatives of the
two upper bounds at $1/2$ are $8/9$ and $4/9$, respectively.
Subtract the first upper bound at $1/2-t$ from $2/3$ and
subtract $2/3$ from the second bound at $1/2+t$. This gives
\[
 \liminf_{t\downarrow0}\frac{2/3-\rho(1/2-t)}{t}\ge\frac89,\qquad
 \limsup_{t\downarrow0}\frac{\rho(1/2+t)-2/3}{t}\le\frac49 .
\]
These inequalities exclude differentiability.
This completes the proof of Theorem~\ref{th:inverse}.
\end{proof}

\section{Proofs of Theorems~\ref{th:cube} and~\ref{th:blocks}}
\label{sec:excess}

Lemma~\ref{lem:construct} gives the lower bounds on the excess
in both theorems. To prove Theorem~\ref{th:cube}, we first
derive upper bounds that hold for arbitrary sets. We then
use the block structure in \eqref{eq:blockmodel} to obtain
the exact bound in Theorem~\ref{th:blocks}.

Let $S$ attain $M(n,d)$ and suppose $E(n,d)>0$.
By Lemma~\ref{lem:mom}, the eigenvalue $\sqrt n$ of $A[S]$
has multiplicity at least $E(n,d)$.
The supports of independent eigenvectors may overlap, so one
cannot add their sizes to bound this multiplicity. We first
show that every vector with a large Rayleigh quotient has large
support. We then apply this estimate to powers of $A[S]/d$
acting on the coordinate vectors and sum the resulting bounds
in a trace identity.

For a real symmetric matrix $B$ and a nonzero vector $v$, the
\emph{Rayleigh quotient} is $\langle v,Bv\rangle/\langle v,v\rangle$.
We write $\|v\|_1=\sum_x|v_x|$, $\|v\|_2=(\sum_x v_x^2)^{1/2}$
and $\supp v=\{x:v_x\ne0\}$. A unit vector has $\|v\|_2=1$.
We extend vectors on $S$ by zero when viewing them on $Q_n$.
In particular $\langle v,A[S]v\rangle$ on $S$ agrees with
$\langle v,Av\rangle$ after extension. The Euclidean operator
norm $\|B\|_{2\to2}$ is the maximum of $\|Bv\|_2$ over unit
vectors $v$. For a real symmetric matrix it is the largest
absolute value of an eigenvalue.

The anticommutation relations limit how much different
directions can contribute to a Rayleigh quotient.
For any real unit vector $v$ and $s_i=\langle v,A_i v\rangle$,
\begin{equation}\label{eq:expect}
 \sum_i s_i^2=\left\langle v,\sum_i s_iA_i v\right\rangle
 \le\left(\sum_i s_i^2\right)^{1/2},\qquad \sum_i s_i^2\le1 .
\end{equation}
Indeed, the squared norm of $\sum_i s_iA_i v$ is $\sum_i s_i^2$
by \eqref{eq:cliff}, so the first inequality is Cauchy--Schwarz.

We will split the support by fixing coordinates. If a mass $m>0$
is divided in proportions $t$ and $1-t$, the increase in the
sum of the terms $-m\ln m$ is $m h(t)$, where
\[
 h(t)=-t\ln t-(1-t)\ln(1-t)\qquad(0\le t\le1)
\]
is the binary entropy with natural logarithms and $0\ln0=0$.
The derivative $h'(t)=\ln((1-t)/t)$ is nonnegative for
$0<t\le1/2$. In the next lemma we split the masses $v_x^2$.
Later we use equal masses on a set of vertices.

\begin{lemma}\label{lem:rough}
Let $2\le d\le n$ and $\Delta(Q_n[S])\le d$. If $v$ is a real
unit vector supported on $S$, then
\[
 \ln|\supp v|\ \ge\ \frac{\ln d}{18d}\,\langle v,Av\rangle^2 .
\]
\end{lemma}
\begin{proof}
Fix a real unit vector $u$ supported on $S$ and a set
$R\subseteq[n]$ of directions. For $i\in R$ put
\[
 p_i=\sum_{x\in S:\,x^i\in S}u_x^2,\qquad
 q_i=\min_{\sigma=0,1}\sum_{x:\,x_i=\sigma}u_x^2,\qquad
 s_i=\langle u,A_i u\rangle .
\]
Each vertex contributes its mass to at most $d$ terms of
$\sum_{i\in R}p_i$. The edges of $Q_n[S]$ in direction $i$ are disjoint.
On the side of smaller mass their endpoints have total mass
at most $q_i$, and on the other side at most $p_i$.
Each edge contributes twice to $s_i$, with the same sign.
Cauchy--Schwarz on the matching of $i$-edges gives
$|s_i|\le 2\sqrt{q_i p_i}$.
Let $H=\sum_{i\in R}h(q_i)$. On $q_i\le1/d$ we have
$h(q_i)\ge q_i\ln d$. On $1/d<q_i\le1/2$ we have
$h(q_i)\ge (\ln d)/d$ by monotonicity. Apply Cauchy--Schwarz
to the first group using $\sum_i p_i\le d$ and
$\sum_{q_i\le1/d}q_i\le H/\ln d$, with both sums restricted
to $R$. The second group has at most $dH/\ln d$ indices.
For that group use \eqref{eq:expect} and Cauchy--Schwarz again.
This gives
\begin{equation}\label{eq:onesplit}
 \left|\sum_{i\in R}s_i\right|
 \le 2\sqrt{dH/\ln d}+\sqrt{dH/\ln d}.
\end{equation}

Now put $m_x=v_x^2$. For $R\subseteq[n]$, partition $\supp v$
by fixing coordinates outside $R$. Thus two points lie in the
same part if and only if they agree outside $R$. We sum only
over nonempty parts. Write $m(U)=\sum_{x\in U}m_x$ for the
mass of a part $U$ and put
\[
 J_R=\sum_U\sum_{x\in U}m_x\ln\frac{m(U)}{m_x}.
\]
For a part $U$ use $u=v\one_U/\sqrt{m(U)}$ in
\eqref{eq:onesplit}, and denote the corresponding fractions by
$q_i(U)$. The split along $i\in R$ replaces $m(U)$ by the two
masses $m(U)q_i(U)$ and $m(U)(1-q_i(U))$. The terms
$-m_x\ln m_x$ cancel on subtraction. This gives
\[
 J_R-J_{R\setminus\{i\}}=\sum_U m(U)h(q_i(U)).
\]
Let $s_i(U)$ be the value of $s_i$ for the normalized vector
on $U$. For $i\in R$, both ends of each $i$-edge in the support
belong to the same part. Thus
$\sum_U m(U)s_i(U)=\langle v,A_i v\rangle$.
Since $\sum_U m(U)=1$, Cauchy--Schwarz gives
\[
 \left(\sum_{i\in R}\langle v,A_i v\rangle\right)^2
 \le\sum_U m(U)\left(\sum_{i\in R}s_i(U)\right)^2
 \le\frac{9d}{\ln d}\sum_U m(U)\sum_{i\in R} h(q_i(U)),
\]
where the last step uses \eqref{eq:onesplit}. Therefore
\[
 \sum_{i\in R}(J_R-J_{R\setminus\{i\}})
 \ge\frac{\ln d}{9d}\left(\sum_{i\in R}\langle v,A_i v\rangle\right)^2.
\]
Let $\bar J_r$ denote the mean of $J_R$ over the $r$-element subsets.
For $1\le r\le n$ each index belongs to $\binom{n-1}{r-1}$
of these sets. Each $(r-1)$-set occurs $n-r+1$ times as
$R\setminus\{i\}$. Since $(n-r+1)\binom n{r-1}=r\binom nr$,
averaging the left side gives $r(\bar J_r-\bar J_{r-1})$.
The mean of the square on the right is at least the square
of the mean. Thus
\[
 r(\bar J_r-\bar J_{r-1})\ge \frac{\ln d}{9d}\frac{r^2}{n^2}
                       \langle v,Av\rangle^2 .
\]
Sum after division by $r$. We have $\bar J_0=0$ and
$\bar J_n=\sum_{m_x>0}m_x\ln(1/m_x)\le\ln|\supp v|$ by concavity of
the logarithm. Since $\sum_{r=1}^n r/n^2\ge1/2$, the result follows.
\end{proof}

Near the first threshold we need a leading constant of one.
For comparison, a subgraph of average degree $d$ in a cube
has at least $2^d$ vertices by Chung et al.~\cite{CFGS}.
A $d$-dimensional face attains this bound. Such a face contains
many coordinate squares. Their negative sign products prevent
all its edges from contributing positively to a single Rayleigh
quotient. The next three lemmas exploit this obstruction.

Give each vertex $x$ of a nonempty set $U$ a sign $\sigma_x$.
We \emph{switch} the signs by replacing $A_{xy}$ on each edge
with $\sigma_xA_{xy}\sigma_y$. We call an edge of $Q_n[U]$ positive
or negative according to its sign after switching. Each vertex
sign occurs twice around a square, so the product of its four
edge signs remains $-1$.
Let $M=|U|$.
For each coordinate $i$ write $q_i$ for the size of its smaller
side in $U$, divided by $M$. Ties may be broken either way.
We allow some edges to be discarded.

\begin{lemma}\label{lem:slice}
Let $L$ be a graph on $U$ whose edges are positive edges of
$Q_n[U]$. Suppose $\Delta(L)\le D$ for a real $D\ge1$. Write
$a=2|E(L)|/M$ and $b=|E(Q_n[U])\setminus E(L)|$.
There is a number $Z\ge0$ such that
\begin{equation}\label{eq:split}
 Z\ge 2a-D-\tfrac12-4b/M,\qquad
 \sum_{i=1}^n h(q_i)\ge Z\ln Z+Z-1.
\end{equation}
\end{lemma}

\begin{proof}
Let $B_i$ be the smaller side and
$U_i=\{x\in B_i:xx^i\in E(L)\}$. Put $p_i=2|U_i|/M$. Each edge in direction $i$ has exactly
one end on the smaller side $B_i$. That end determines the edge
uniquely, so $\sum_i|U_i|=|E(L)|$ and $\sum_i p_i=a$. For $x\in U_i$, all incident edges of $L$ except
$xx^i$ stay on the side $B_i$. If $e_L(U_i)$ counts edges of $L$
inside $U_i$, then
\[
 \sum_{x\in U_i}(d_L(x)-1)\le 2e_L(U_i)+D(|B_i|-|U_i|),
\]
where $d_L(x)$ is the degree of $x$ in $L$. Indeed, each edge
inside $U_i$ is counted twice, and an edge leaving $U_i$
within $B_i$ uses one of at most $D$ incidences at its other
end in $B_i\setminus U_i$. Equivalently,
\[
 D(2|U_i|-|B_i|)
 \le |U_i|+\sum_{x\in U_i}(D-d_L(x))+2e_L(U_i).
\]
Every edge $xy$ counted by $e_L(U_i)$ has a direction other
than $i$, since both ends are in $B_i$. Thus $x,y,y^i,x^i$
are four distinct vertices of $U$ forming a coordinate square.
The edges $xy,xx^i,yy^i$ are all in $L$, so their signs are
positive. The fourth edge $x^iy^i$ is negative and was discarded.
Conversely, fix a discarded edge $uv$ and one of its ends $u$.
For it to arise in this way we must have $uu^i\in E(L)$,
leaving at most $d_L(u)\le D$ choices of $i$. Each such $i$
determines just one opposite edge $u^iv^i$. Thus
$\sum_i e_L(U_i)\le Db$. Each $x$ lies in at most $d_L(x)$ of
the sets $U_i$. In particular,
\[
 \sum_i\sum_{x\in U_i}(D-d_L(x))
 \le D\sum_{x\in U}(D-d_L(x))=DM(D-a).
\]
The right-hand side of the inequality for $D(2|U_i|-|B_i|)$
is nonnegative, so it also bounds the positive part of the
left-hand side. Write $v_+=\max\{v,0\}$. After summation and
division by $DM$, we obtain
\begin{equation}\label{eq:defect}
 \sum_i(p_i-q_i)_+
 \le\frac{a}{2D}+(D-a)+\frac{2b}{M}.
\end{equation}

Let $u_x=\sigma_x/\sqrt M$ on $U$ and $u_x=0$ elsewhere.
Put $s_i=\langle u,A_i u\rangle$. By \eqref{eq:expect},
$\sum_i s_i^2\le1$. In $s_i$ the edges retained in
direction $i$ contribute $p_i$ and each discarded edge of that
direction contributes $\pm2/M$. Therefore
$\sum_i(p_i-s_i)_+\le 2b/M$.

Take $z_i=\min\{q_i,(s_i)_+\}$ and $Z=\sum_i z_i$. Since
$p_i-z_i\le(p_i-q_i)_++(p_i-s_i)_+$, we obtain from
\eqref{eq:defect}
\[
 Z\ge a-\frac{a}{2D}-(D-a)-\frac{4b}{M}
    \ge 2a-D-\frac12-\frac{4b}{M}.
\]
Also $0\le z_i\le |s_i|$, so $\sum_i z_i^2\le1$. For $Z>0$, convexity
of $-\ln$ with weights $z_i/Z$ on the positive terms gives
\[
 \sum_{z_i>0}z_i\ln(1/z_i)\ge Z\ln\frac{Z}{\sum_i z_i^2}
 \ge Z\ln Z.
\]
When $Z=0$ all $z_i$ vanish and the inequality
$\sum_{z_i>0}z_i\ln(1/z_i)\ge Z\ln Z$ reads $0\ge0$.
The function $h$ is nondecreasing on $[0,1/2]$, where
$h(z)\ge z\ln(1/z)+z-z^2$ by $-\ln(1-z)\ge z$.
The second inequality now follows from $\sum_i z_i^2\le1$.
\end{proof}

We apply the preceding lemma to the coordinate sections of a set.
The edge deletions let us control their degrees after restriction.

\begin{lemma}\label{lem:size}
Suppose $F$ is a nonempty subset of the cube,
$\Delta(Q_n[F])\le d$ and $2\le d\le n$. Give $F$ vertex signs
as above. Write $N=|F|$, let $\bar d=2|E(Q_n[F])|/N$ be its
average degree and let $b_0$ count its negative edges. With
$\beta=1-\bar d/d+2b_0/(dN)$, one has
\begin{equation}\label{eq:size}
 \ln N\ge d\ln d-(4\beta d+24\sqrt d)(\ln d+2).
\end{equation}
\end{lemma}

\begin{proof}
For $R\subseteq[n]$ partition $F$ by fixing the coordinates outside
$R$. Let $\mathcal P_R$ be the set of nonempty parts, and set
\[
 H_R=\frac1N\sum_{U\in\mathcal P_R}|U|\ln|U|,
 \qquad
 \bar H_r=\binom nr^{-1}\sum_{|R|=r}H_R.
\]
We use $\av_{|R|=r}$ for the arithmetic mean over all
$r$-subsets of $[n]$, abbreviated to $\av_R$ when $r$ is fixed. For $i\in R$, splitting $U$ into its two sides in coordinate
$i$ decreases its contribution by $|U|h(q_i(U))/N$, where
$q_i(U)$ is the smaller fraction in $U$. Summation over $R$ and
$i\in R$ gives
\begin{equation}\label{eq:telescope}
 \bar H_r-\bar H_{r-1}=\frac1r\av_{|R|=r}
 \sum_{U\in\mathcal P_R}\frac{|U|}{N}\sum_{i\in R}h(q_i(U)).
\end{equation}
Indeed each $(r-1)$-set arises $n-r+1$ times on removing $i$.
The differences are nonnegative, $\bar H_0=0$ and $\bar H_n=\ln N$.

Fix $r$ with $u=rd/n\ge1$ and let $D=\lceil u\rceil$.
For $x\in F$ let $c_R(x)$ count its neighbours in its part.
If $x$ has $j$ neighbours in $F$, each of their directions occurs
in a fraction $r/n$ of the sets $R$, and two distinct directions
occur together in a fraction $r(r-1)/(n(n-1))\le(r/n)^2$.
Count ordered pairs of distinct incident directions to obtain
\[
 \av_R c_R(x)^2=\frac{jr}{n}
        +j(j-1)\frac{r(r-1)}{n(n-1)}.
\]
Since $\av_R c_R(x)=jr/n$, subtraction of $(jr/n)^2$ gives
$\av_R(c_R(x)-jr/n)^2\le jr/n\le u$.
As $jr/n\le D$, Cauchy--Schwarz gives
$\av_R(c_R(x)-D)_+\le\sqrt u$.

Within each part discard every negative edge. At each vertex
whose remaining degree exceeds $D$, delete incident edges until
the degree is at most $D$. Each such deletion reduces the sum of
the positive excesses over $D$ by at least one, since $D$ is an
integer. Write $b_R$ for the total number of edges discarded across
the parts and $a_R$ for the average degree left on $F$.
If $b_R^-$ counts the negative edges inside the parts, we
have $b_R\le b_R^-+\sum_{x\in F}(c_R(x)-D)_+$. Every edge of
$Q_n[F]$ lies in a part exactly when its direction is in $R$,
so $\av_R b_R^-=(r/n)b_0$. Each discarded edge reduces
the degree sum by two. Hence
\begin{equation}\label{eq:prune}
 B:=\av_R b_R/N\le \frac rn\,\frac{b_0}{N}+\sqrt u,
 \qquad \av_R a_R=\frac rn\bar d-2B.
\end{equation}
All averages here run over the $\binom nr$ sets of size $r$.

Apply Lemma~\ref{lem:slice} to each part, with its retained graph.
Coordinates outside $R$ give zero terms. Denote the mean of the
resulting numbers $Z$ by $\bar Z$, with weights $|U|/N$ within
each partition and equal weights on the partitions.
By \eqref{eq:split} and \eqref{eq:prune},
\[
 \bar Z\ge 2(r/n)\bar d-D-\tfrac12-8B
 \ge u-4\beta u-10\sqrt u.
\]
To check the coefficient of $B$, the term $2a$ in
\eqref{eq:split} loses $4B$ when we use \eqref{eq:prune}.
The discarded-edge term loses another $4B$. As $D\le u+1$,
the first lower bound is at least
\[
 u-\left(2(1-\bar d/d)+\frac{8b_0}{dN}\right)u
       -8\sqrt u-\tfrac32 .
\]
Here the coefficient in parentheses is at most $4\beta$, and
$u\ge1$.

The lower bound on $\bar Z$ can be negative. We use the tangent
inequality at $u$ before substituting it. For $z\ge0$,
\[
 z\ln z+z\ge u\ln u+u+(z-u)(\ln u+2),
\]
by convexity, including $z=0$ by continuity. Average this
inequality with $z=Z$. Since $\ln u+2>0$, \eqref{eq:split}
and \eqref{eq:telescope} give
\[
 r(\bar H_r-\bar H_{r-1})\ge u(\ln u+1)
          -(4\beta u+10\sqrt u)(\ln u+2)-1.
\]

Sum after division by $r$ over $\lceil n/d\rceil\le r\le n$.
The main sum is at least $\int_1^d(\ln t+1)\,\dd t=d\ln d$.
Indeed the successive right endpoints $u=rd/n$ have spacing $d/n$,
and the first interval meeting $[1,d]$ can be shortened at its
left end. Also $\sum u/r\le d$ and
$\sum\sqrt u/r\le\sqrt{d/n}\sum_{r=1}^n r^{-1/2}\le2\sqrt d$.
Since $u\ge1$, the sum of the remaining terms $1/r$ is at
most $\sum\sqrt{u}/r\le2\sqrt d$. Thus the total error is at
most $(4\beta d+20\sqrt d)(\ln d+2)+2\sqrt d$. The omitted
differences are nonnegative.
Since $2\sqrt d\le4\sqrt d(\ln d+2)$, this proves
\eqref{eq:size}.
\end{proof}

\begin{lemma}\label{lem:support}
Let $\Delta(Q_n[S])\le d$ with $2\le d\le n$. If a real unit
vector $v$ supported on $S$ satisfies
$\langle v,Av\rangle\ge(1-\ep)d$ for some $0<\ep\le1$, then
\[
 \ln|\supp v|
 \ge d\ln d-(12\sqrt\ep\,d+24\sqrt d)(\ln d+2).
\]
\end{lemma}

\begin{proof}
Write $g_x=|v_x|$, and give $x$ the sign of $v_x$, choosing $+1$
at zero. All edges in this proof are unordered edges of $Q_n[S]$
and $d_S(x)$ is the degree there. Direct expansion gives
\begin{equation}\label{eq:energy}
 \sum_{x\in S}(d-d_S(x))g_x^2+
 \sum_{xy}(v_x-A_{xy}v_y)^2=d-\langle v,Av\rangle\le\ep d .
\end{equation}
Let $F_t=\{x\in S:g_x^2>t\}$ for $t\ge0$. Write $e_t,b_t$ for
the numbers of all edges and of negative edges within $F_t$,
respectively, with the signs fixed above.
The quantity $d|F_t|-2e_t$ is the sum of
$\sum_{x\in F_t}(d-d_S(x))$ and the number of edges in
$Q_n[S]$ with exactly one end in $F_t$. An edge $xy$ has this
property for an interval of length $|g_x^2-g_y^2|$. Thus
\[
 \int_0^\infty(d|F_t|-2e_t)\,\dd t
 =\sum_x(d-d_S(x))g_x^2+\sum_{xy}|g_x^2-g_y^2|
 \le\ep d+\sqrt{2\ep}\,d .
\]
Indeed, $|g_x-g_y|\le|v_x-A_{xy}v_y|$ and
$\sum_{xy}(g_x+g_y)^2\le2\sum_x d_S(x)g_x^2\le2d$.
Cauchy--Schwarz applied to $|g_x-g_y|(g_x+g_y)$ and
\eqref{eq:energy} give the last inequality. A negative edge
contributes to $b_t$ for an interval of length $\min(g_x^2,g_y^2)$.
Its energy in \eqref{eq:energy} is
$(g_x+g_y)^2\ge4\min(g_x^2,g_y^2)$. Hence
$2\int_0^\infty b_t\,\dd t\le\ep d/2$.
Since $\int_0^\infty |F_t|\,\dd t=1$, some nonempty $F_t$
satisfies
\[
 \frac{d|F_t|-2e_t+2b_t}{d|F_t|}
 \le \tfrac32\ep+\sqrt{2\ep}\le3\sqrt\ep .
\]
In fact, all these integrals are finite sums over the intervals
cut out by zero and the positive values of $g_x^2$. If the
ratio were larger on every nonempty level, multiplication by
$d|F_t|$ and integration would contradict the two bounds above.
The ratio is exactly $\beta$ in Lemma~\ref{lem:size}, since the
average degree in $F_t$ is $2e_t/|F_t|$. Also
$\Delta(Q_n[F_t])\le d$ because $F_t\subseteq S$. By
Lemma~\ref{lem:size} with $\beta\le3\sqrt\ep$,
\[
 \ln|\supp v|\ge\ln|F_t|\ge
 d\ln d-(12\sqrt\ep\,d+24\sqrt d)(\ln d+2).\qedhere
\]
\end{proof}

\begin{lemma}\label{lem:iterate}
Let $\Delta(Q_n[S])\le d$ with $d\ge2$ and put $T=A[S]/d$.
Suppose every real unit vector on $S$ with support size at most
$(d+1)M$ has Rayleigh quotient for $A[S]$ at most $\gamma d$,
where $M>0$ and $0\le\gamma\le1$. Then for every real vector $v$ on $S$ with $\|v\|_1\le1$,
\begin{equation}\label{eq:iterate}
 \|Tv\|_2\le\gamma\|v\|_2+M^{-1/2}.
\end{equation}
Moreover, $\|Tv\|_1\le\|v\|_1$ and $\|Tv\|_2\le\|v\|_2$
for every $v$ on $S$.
\end{lemma}
\begin{proof}
The absolute column and row sums of $T$ are at most one.
The column sums bound the $\ell_1$ operator norm. At a largest
coordinate in modulus of an eigenvector, the row bound shows
that every eigenvalue has modulus at most one. Symmetry then
gives the Euclidean norm bound. Let $w$ agree with $v$ when
$|v_x|\ge1/M$ and be zero elsewhere. It has at most $M$ nonzero
coordinates, since $\|v\|_1\le1$. Also
$\|v-w\|_2^2\le M^{-1}\sum_{|v_x|<1/M}|v_x|\le M^{-1}$.

Let $U$ be the union of $\supp w$ and its neighbours in $S$. Then $|U|\le(d+1)M$. If $U$ is
nonempty, a unit vector on $U$ extends by zero to one covered
by the hypothesis. Thus the largest eigenvalue of $T[U]$ is
at most $\gamma$. The diagonal matrix of parity signs on $U$
conjugates $T[U]$ to $-T[U]$, since the ends of each edge have
opposite parity. Hence all eigenvalues lie in $[-\gamma,\gamma]$.
Every coordinate of $Tw$ outside $U$ vanishes, since it has
no neighbour in $\supp w$. On $U$ the vector $Tw$ agrees with
$T[U]$ applied to the restriction of $w$. Thus
$\|Tw\|_2\le\gamma\|w\|_2$, also when $U$ is empty. This last
case includes $M<1$, when $\|v\|_1\le1$ forces $w=0$. Therefore
\[
 \|Tv\|_2\le\|Tw\|_2+\|T(v-w)\|_2
          \le\gamma\|v\|_2+M^{-1/2}.\qedhere
\]
\end{proof}

\pdfbookmark[2]{Proof of Theorem \getrefnumber{th:cube}}{proof.cube}
\begin{proof}[Proof of Theorem~\ref{th:cube}]
By Lemma~\ref{lem:construct}, $E(n,d)>0$. Its two lower bounds
on $E(n,d)/2^n$ give the upper bounds in \eqref{eq:wide}
and \eqref{eq:main} on taking negative logarithms.

Choose $S$ of size $M(n,d)$ satisfying the degree bound.
Put $T=A[S]/d$ and $q=\sqrt n/d$. By Lemma~\ref{lem:mom},
$q$ is an eigenvalue of $T$ with multiplicity at least $E(n,d)$.
All even powers of real eigenvalues are nonnegative, and
$T^{2j}=(T^j)^{\mathsf T}T^j$ by symmetry. Hence for every
integer $j\ge0$,
\begin{equation}\label{eq:trace}
 E(n,d)q^{2j}\le\tr T^{2j}=\sum_{x\in S}\|T^j e_x\|_2^2 ,
\end{equation}
where $e_x$ is the coordinate unit vector at $x$.

For \eqref{eq:wide} put
\[
 B=\frac{n\ln d}{72d}-\ln(d+1).
\]
By Lemma~\ref{lem:rough}, a unit vector supported on at most
$(d+1)e^B$ points has Rayleigh quotient at most $\sqrt n/2$.
Indeed, its squared Rayleigh quotient is at most
$(18d/\ln d)(B+\ln(d+1))=n/4$.
Apply Lemma~\ref{lem:iterate} with $M=e^B$ and $\gamma=q/2$.
Since $\|e_x\|_1=1$ and $T$ does not increase the $\ell_1$
norm, \eqref{eq:iterate} applies at every step. Thus
\[
 \|T^je_x\|_2\le(q/2)^j+e^{-B/2}\sum_{i=0}^{j-1}(q/2)^i
       \le(q/2)^j+2e^{-B/2},
\]
where the sum is empty at $j=0$ and $0<q\le1$.
If $B\ge0$ take $j=\lfloor B/(2\ln(2/q))\rfloor$.
Then $e^{-B/2}\le(q/2)^j$. By \eqref{eq:trace},
$E(n,d)q^{2j}\le9|S|(q/2)^{2j}$. Cancel $q^{2j}$ and use
$|S|\le2^n$ to obtain $L(n,d)\ge j\ln4-\ln9$. The floor in
$j$ loses at most $\ln4$, so
\begin{equation}\label{eq:coarse}
 L(n,d)\ge \frac{B\ln2}{\ln(2/q)}-\ln36 .
\end{equation}
For $B<0$ the right-hand side is negative, so the inequality
still holds.

To absorb the additive terms, put $u=n/d\ge1$ and
$V=u\ln d/(1+\ln(1/q))$. When $u\ge288$, we have
$\ln(d+1)\le2\ln d$ and $B\ge u\ln d/144$.
Thus $L(n,d)\ge (\ln2)V/144-\ln36$. Also $L(n,d)\ge\ln2$
because $E(n,d)\le2^{n-1}$. Thus
\[
 \frac{\ln 2}{144}V\le L(n,d)+\ln36
           \le(1+\ln36/\ln2)L(n,d).
\]
For $u<288$, the identity $\ln d=2\ln(1/q)+\ln u$ gives
$V\le288(2+\ln288)$, so $L(n,d)\ge\ln2$ again suffices.
The smaller of the two resulting positive constants works
for every $u$. This proves \eqref{eq:wide}.

We now prove \eqref{eq:main}. Write $\delta=1-q$.
If $\delta\ge1/4$ the asserted lower bound follows from $L(n,d)\ge0$
by increasing $C$. Suppose $\delta<1/4$. Define
\[
 \tau=\max\{\sqrt\delta,d^{-1/2}\},\qquad
 p=\lfloor\log_2(1/\tau)\rfloor,\qquad D=12d(\ln d+2).
\]
Then $\tau\le2^{-p}<2\tau$. For $0\le i\le p$ put
\[
 \ep_i=4^{-i},\qquad
 B_i=d\ln d-24\sqrt d(\ln d+2)-1-\ln(d+1)-D2^{-i}.
\]
If a unit vector $v$ on $S$ has Rayleigh quotient at least
$(1-\ep_i)d$,
Lemma~\ref{lem:support} gives
$\ln|\supp v|\ge B_i+\ln(d+1)+1$, since $\sqrt{\ep_i}=2^{-i}$.
Such a vector cannot be supported on at most $(d+1)e^{B_i}$
points. Lemma~\ref{lem:iterate}, with $M=e^{B_i}$ and
$\gamma=1-\ep_i$, now gives
\[
 \|Tv\|_2\le(1-\ep_i)\|v\|_2+e^{-B_i/2}
 \qquad(\|v\|_1\le1).
\]

The cutoff $B_i$ increases as the contraction becomes weaker.
We use the stronger contractions first, so that the last stage
only needs to account for $B_p-B_{p-1}$ when $p\ge1$.
Set $W_i=2e^{-B_i/2}/\ep_p$. Since $B_0<0$ and $\ep_p\le1$,
we have $\|e_x\|_2=1\le W_0$. During stage $i\ge1$, write
$v=T^k e_x$ for the current vector. Its $\ell_1$ norm is at
most one. If $\|v\|_2\ge W_i$, then
\[
 e^{-B_i/2}=\ep_p W_i/2\le \ep_i\|v\|_2/2,
 \qquad \|Tv\|_2\le(1-\ep_i/2)\|v\|_2 .
\]
Once the norm is below $W_i$ it stays there by contraction.
If a stage starts with norm at most $W_{i-1}$, it suffices to take
\[
 j_i=\left\lceil\frac{B_i-B_{i-1}}{\ep_i}\right\rceil
     =\lceil D2^i\rceil
\]
steps. Indeed, unless the norm drops below $W_i$ earlier, its
ratio to the initial norm is at most
$\exp(-j_i\ep_i/2)\le\exp(-(B_i-B_{i-1})/2)=W_i/W_{i-1}$.
Induction over the stages gives $\|T^j e_x\|_2\le W_p$
for every $x$, with the same number of steps
\[
 j=\sum_{i=1}^p j_i\le D(2^{p+1}-2)+p\le 3D2^p .
\]
When $p=0$, $j=0$ and the initial bound suffices.
By \eqref{eq:trace}, $E(n,d)q^{2j}\le 2^n W_p^2$. Thus
\[
 L(n,d)\ge B_p-\ln(4/\ep_p^2)-2j\ln(1/q).
\]
Since $0\le\delta<1/4$, we have
$\ln(1/q)=-\ln(1-\delta)\le\delta/(1-\delta)\le2\delta$.
Also $2^{-p}\ge\tau$ gives $\ep_p\ge1/d$ and
$\delta 2^p\le\delta/\tau\le\sqrt\delta$, including $\delta=0$.
Thus $2j\ln(1/q)\le12D\sqrt\delta$ and
$\ln(4/\ep_p^2)\le\ln(4d^2)$. The last term subtracted
in $B_p$ is smaller than $2D\tau$. Since
$d\tau\le d\sqrt\delta+\sqrt d$, these estimates prove
the lower bound of \eqref{eq:main}.

For $\sqrt n\le d\le K\sqrt n$ with fixed $K$, one has
$\sqrt n/K\le n/d\le\sqrt n$ and $0\le\ln(d/\sqrt n)\le\ln K$.
Hence \eqref{eq:wide} has order $\sqrt n\ln n$ on both sides.
When $d/\sqrt n\to1$ we have $\delta\to0$ and $d\to\infty$,
so the error in the lower bound in \eqref{eq:main} is $o(d\ln d)$.
For the upper bound, $b\le d$ and
$(1+\lceil\log_2 d\rceil)\ln2\le\ln d+2\ln2$.
This proves the equivalence. For $d=\lceil\sqrt n\rceil$,
$0\le d-\sqrt n<1$, so $\delta<1/d$. Division by $\ln2$ gives
\eqref{eq:first}.
This completes the proof of Theorem~\ref{th:cube}.
\end{proof}

We now take $n=d^2$ and $d\ge16$. Lemma~\ref{lem:construct} gives
a set of maximum degree at most $d$ and excess $P_d^d$.
To prove Theorem~\ref{th:blocks}, we must show that no choice
of the block tests or the outer function in \eqref{eq:blockmodel}
can give a larger excess under this degree bound.
The excess factors into a contribution from each block and one
from the outer function. Within each block the maximum degrees
on the two parity classes can differ. We therefore need a
weighted degree bound that distinguishes the two ends of an edge.

Orient edges from bit zero to bit one in the coordinate that
changes. In Mathews' bound \cite{Mat}, a direction
has a single weight. Karasev \cite{Kar} distinguished
incoming and outgoing edges with two fixed weights in a proof
using exterior algebra. Here an edge of direction $i$ contributes
$c_i(0)$ at the zero end and $c_i(1)$ at the one end. The diagonal
change of scale below gives a bound on these weights and
identifies the components responsible for equality.

\begin{lemma}\label{lem:weighted}
Let $U\subseteq Q_m$ have excess $e=|U|-2^{m-1}>0$.
For each $i\in[m]$ let $c_i(0),c_i(1)>0$. Suppose
\[
 \sum_{i:\,x^i\in U}c_i(x_i)\le D \qquad(x\in U).
\]
Then $\sum_i c_i(0)c_i(1)\le D^2$. If equality holds, there
are at least $e$ connected components of $Q_m[U]$ in each of
which every vertex attains the displayed bound and every
direction occurs. In each such component one can choose signs
$\sigma_x\in\{-1,1\}$ so that $A_{xy}=\sigma_x\sigma_y$ on
every edge.
\end{lemma}
\begin{proof}
Use the signed coordinate matrices in dimension $m$. Put
$w_i=\sqrt{c_i(0)c_i(1)}$ and $B=\sum_i w_i A_i$.
By Lemma~\ref{lem:mom}, $B[U]$ has the eigenvalue
$\|w\|_2=(\sum_i c_i(0)c_i(1))^{1/2}$ with multiplicity at
least $e$. Let $P$ be diagonal on $U$, with
$P_{xx}=\prod_i c_i(x_i)^{-1/2}$. The entry of $P^{-1}B[U]P$
at $x,x^i$ has modulus
\[
 w_i\frac{P_{x^i,x^i}}{P_{xx}}
 =w_i\sqrt{\frac{c_i(x_i)}{c_i(1-x_i)}}=c_i(x_i).
\]
The diagonal entries of $P$ are positive, so the signs of
the entries are unchanged. The absolute row sums are at most
$D$. Similarity preserves the eigenvalue and its eigenspace
dimension. The eigenvector equation in a row where an
eigenvector for $\|w\|_2$ has largest modulus gives
$\|w\|_2\le D$.

Now suppose $\|w\|_2=D$ and write $R=P^{-1}B[U]P$.
The connected components of $Q_m[U]$ give the diagonal blocks
of $R$. In one such block carrying the eigenvalue $D$ take a
real eigenvector $v\ne0$ for $D$. Choose $x$ with $|v_x|$
maximal. Then
\[
 D|v_x|=\left|\sum_y R_{xy}v_y\right|
 \le\sum_y |R_{xy}|\,|v_y|
 \le |v_x|\sum_y|R_{xy}|\le D|v_x|.
\]
Equality forces the row sum of absolute values to be $D$.
Every edge has positive weight in modulus, so all neighbours
of $x$ attain the same maximum modulus. Each can now play the
role of $x$, and connectedness gives this conclusion throughout
the component. Equality in the triangle inequality implies
that $R_{xy}v_y$ has the sign of $v_x$ on each edge.
Thus $\sigma_x=\operatorname{sgn}(v_x)$ gives
$A_{xy}=\sigma_x\sigma_y$.

Every nonzero eigenvector for $D$ on this component is nonzero
at every vertex. Evaluation at one vertex is therefore injective
on its eigenspace, which has dimension at most one. The dimensions
add over components, so at least $e$ components carry $D$.
If direction $i$ were absent from one of them, the restriction
of $B$ to its vertices would also be a principal submatrix of
$\sum_{j\ne i}w_jA_j$. Its norm is at most the norm of the full
matrix, as is seen by extending vectors by zero and then restricting
their images. By \eqref{eq:cliff} this bound is
$\sqrt{D^2-w_i^2}<D$, contrary to the eigenvalue $D$.
\end{proof}

\begin{lemma}\label{lem:local}
Suppose $U\subseteq Q_m$ has positive excess $e$, and the degrees
on the two parity classes of $Q_m[U]$ are at most $r$ and $s$,
respectively, where $1\le r\le s$ are integers. Then $rs\ge m$.
If $rs=m$, then
\[
 e\le P_m\quad(r=1),\qquad
 e\le\frac{2^{m-1}}{m^{3/2}-1}\quad(r\ge2).
\]
In the second case $2e<P_m$ for $m\ge16$.
\end{lemma}
\begin{proof}
By Lemma~\ref{lem:mom}, $A[U]$ has eigenvalue $\sqrt m$
with multiplicity at least $e$. Let $P$ be diagonal with entries
$\sqrt{s/r}$ on the first side and $1$ on the second.
Every edge crosses between sides, so $P A[U]P^{-1}$ multiplies
rows on the first side by $\sqrt{s/r}$ and those on the second by
$\sqrt{r/s}$. The two absolute row bounds are therefore
$r\sqrt{s/r}=s\sqrt{r/s}=\sqrt{rs}$. Hence $\sqrt m\le\sqrt{rs}$.
Suppose $rs=m$. On any component carrying the eigenvalue
$\sqrt m$, the largest-coordinate argument in the proof of
Lemma~\ref{lem:weighted} applies to $P A[U]P^{-1}$.
It uses only equality in the absolute row bound and the fact
that both entries on each edge are nonzero with the same sign.
Every row in the component attains its bound, so the two
degrees are exactly $r$ and $s$. The signs are products of
vertex signs, and evaluation at one vertex is injective on the
eigenspace. Thus at least $e$ components have these properties.

The product of the edge signs around any cycle of such a
component is one. In particular the component contains no
coordinate square. The component is induced in $Q_m$, since
every cube edge between its vertices belongs to $Q_m[U]$.
Consequently it cannot even contain all four vertices of a
coordinate square.

For $r=1$ the components in question are full stars with all $m$
neighbours of their centres present. Take the centres on the second side, also when $m=1$.
They have the same parity, and distinct components have disjoint
vertex sets. Their open neighbourhoods are therefore disjoint,
giving $e\le P_m$.

For $r\ge2$ fix one of these components $H$ and a vertex $x$
of degree $s$ on the second side. Consider three-step walks
from $x$ that never reverse the preceding edge. There are
$s$ choices for the first step, $r-1$ for the second and $s-1$
for the third. Consecutive directions differ. If the first
and third coincided, the four vertices would be
$x,x^i,x^i+e_j,x^j$ with $i\ne j$. They are distinct and
$x^j$ is adjacent to $x$ in $H$, a forbidden square.
The three directions are therefore distinct. The endpoint
has Hamming distance three from $x$, so the walk is a simple
shortest path in both $H$ and the cube.

Suppose two of these paths have the same endpoint. If the first
uses directions $i,j,k$, its endpoint is $x+e_i+e_j+e_k$, so
the other path uses the same three directions in some order.
It cannot start with $j$, since $x^j$ would complete a square
with $x,x^i,x+e_i+e_j$. Nor can it end with $j$, since
$x+e_i+e_k$ would complete a square with $x^i,x+e_i+e_j$ and
the endpoint. Thus $j$ is the middle direction. The only other
order is $k,j,i$. For each ordering the corresponding matrix
product has, in the row of $x$ and the column of the endpoint,
the product of the three edge signs along the path. Three
interchanges of distinct matrices give $A_kA_jA_i=-A_iA_jA_k$.
This is impossible, since in either path the internal vertex
signs cancel and the product is the same product of endpoint
signs.

The first side thus contains at least $s+s(r-1)(s-1)$ distinct
vertices at distances one and three from $x$. The ratio of the
second side to the first is $r/s$ by counting edges. Hence
\[
 |H|\ge(r+s)(1+(r-1)(s-1))\ge (r+s)rs/2\ge m^{3/2}.
\]
The middle inequality follows from $(r-2)(s-2)\ge0$.
As $|U|=2^{m-1}+e\ge e m^{3/2}$, we get the asserted bound.
For $m\ge16$ we have $m^{3/2}\ge4m$ and $h_m\le2m-1$,
so $m^{3/2}-1>2h_m$. Now Lemma~\ref{lem:pack} gives
$2e<2^{m-1}/h_m\le P_m$.
\end{proof}

\pdfbookmark[2]{Proof of Theorem \getrefnumber{th:blocks}}{proof.blocks}
\begin{proof}[Proof of Theorem~\ref{th:blocks}]
Lemma~\ref{lem:construct} gives the required lower bound.
Let $S$ have the form \eqref{eq:blockmodel} with $\Delta(Q_{d^2}[S])\le d$.
We may assume that $S$ has positive excess.
Write $\psi(x)=(\psi_i(x^{(i)}))_{i=1}^d$. Here $x^{(i)}$ is
a block of $d$ bits, whereas $y^i$ for $y\in Q_d$ will denote a
single bit flip. The two fibres of $\psi_i$ are its inverse
images of zero and one. Write $a_i$ for the sum of $\chi(u)$
over all $u$ in the zero fibre. Its sum over the other fibre
is $-a_i$ because the parity signs sum to zero on $Q_d$.
The identity $2\one_S(x)-1=\chi(x)F(\psi(x))$ shows that
the sum of the right side is twice the excess. If $a_i=0$,
both fibre sums vanish and summation over block $i$ alone gives
zero for each fixed choice of the other blocks. This contradicts
positive excess. If $a_i<0$, replace $\psi_i$ by $1-\psi_i$ and
replace $F(y)$ by $F(y^i)$. These changes preserve $S$ and
reverse the sign of $a_i$. We may therefore assume that every
$a_i$ is positive.

Put
\[
 U_i=\{u\in Q_d:\chi(u)=(-1)^{\psi_i(u)}\},\qquad
 V=\{y\in Q_d:\chi(y)=F(y)\}.
\]
The two parity classes in $U_i$ are both nonempty, since the first
fibre has positive parity sum and the second negative parity sum.
Since the sum of $\chi(u)(-1)^{\psi_i(u)}$ over $Q_d$ equals
$2a_i$, we have $|U_i|=2^{d-1}+a_i$. For a fixed $y$,
the sum of $\chi(x)$ over $\psi(x)=y$ is the product of the
block sums $(-1)^{y_i}a_i$. We obtain
\begin{equation}\label{eq:factor}
 |S|-2^{d^2-1}
 =\frac12\sum_y F(y)\chi(y)\prod_i a_i
 =\big(|V|-2^{d-1}\big)\prod_i a_i .
\end{equation}
In particular $V$ has positive excess.

For $\lambda\in\{0,1\}$ let $c_i(\lambda)$ be the maximum degree
in $Q_d[U_i]$ at vertices with $\psi_i(u)=\lambda$.
These are the two parity classes of $U_i$. Since $U_i$ has more
than half the vertices, it contains an edge, so both maxima are
positive. Apply Lemma~\ref{lem:local} with the smaller of the two
maxima as $r$ and the larger as $s$. We get $c_i(0)c_i(1)\ge d$.

Fix $y\in V$. For each $i$ choose $u_i\in U_i$ of label $y_i$
and degree $c_i(y_i)$ in $Q_d[U_i]$. We can concatenate
all these choices, since the blocks are disjoint.
The resulting point $x$ satisfies $\psi(x)=y$ and
$\chi(x)=\prod_i\chi(u_i)=\chi(y)=F(y)$, so $x\in S$.
A bit flip in block $i$ reverses its parity. The new block
lies in $U_i$ exactly when its label changes. If the label
stays fixed, the global parity changes while $F$ stays fixed,
so the new point leaves $S$. If the label changes, the new point
is in $S$ precisely when $F(y^i)=-F(y)$, equivalently when
$y^i\in V$. We have therefore proved the exact degree identity
\[
 d_S(x)=\sum_{i:\,y^i\in V} c_i(y_i)\le d .
\]
This argument has used no information about degrees in $S^c$.
We may apply Lemma~\ref{lem:weighted} to $V$ with $D=d$,
since $V$ has positive excess and the displayed row bound
holds for every $y\in V$. Together with the lower bound
$c_i(0)c_i(1)\ge d$ for each $i$, this yields
\[
 d^2\le\sum_{i=1}^d c_i(0)c_i(1)\le d^2.
\]
Hence every product equals $d$.

Let $J$ consist of the positions with both costs at least two
and put $t=|J|$. At every other position the costs are $1,d$.
We claim that $|V|-2^{d-1}\le2^t$.
Consider a component supplied by Lemma~\ref{lem:weighted}
in the equality case. It contains an edge in each of $d\ge2$ directions.
Since it is connected it has a vertex of degree at least two. In direction
$i\notin J$, each edge has one endpoint of cost $d$. That endpoint
has no other incident edge by the row bound. Every vertex of degree
at least two in this component must be on the cost-one side of
this coordinate.
Indeed, take any such vertex $v$ and suppose its $i$th bit has
cost $d$. Since the component contains an $i$-edge, there is
a path from $v$ to the cost-one side. Choose a shortest one.
It has no repeated vertex and its last edge is the first
$i$-edge. The penultimate vertex has cost $d$ in this direction
and must have degree one. If it is $v$, this contradicts the
choice of $v$. Otherwise it has two distinct neighbours on
the path, again a contradiction.

Thus $v$ has prescribed bits at every position outside $J$.
Only $2^t$ vertices meet all those prescriptions. Since the
components are disjoint and Lemma~\ref{lem:weighted} supplies
at least $|V|-2^{d-1}$ of them, the claim follows.

For $i\notin J$ we have $a_i\le P_d$ by
Lemma~\ref{lem:local}. For $i\in J$ the same lemma gives
$2a_i<P_d$. By \eqref{eq:factor},
\[
 |S|-2^{d^2-1}\le2^t P_d^{\,d-t}(P_d/2)^t=P_d^d,
\]
with strict inequality if $t>0$. When $d$ is a power of two,
\eqref{eq:P} gives $P_d=2^{d-1}/d$.
This completes the proof of Theorem~\ref{th:blocks}.
\end{proof}

\section{Concluding remarks}\label{sec:conclusion}

When $n=d^2$, Theorem~\ref{th:cube} determines the leading term
$d\log_2 d$ of $\log_2(2^{d^2}/E(d^2,d))$. For $d\ge16$ a power
of two, Theorem~\ref{th:blocks} gives the exact maximum excess
$2^{d^2}/(2d)^d$ among sets of the form \eqref{eq:blockmodel}.
For this class, the corresponding logarithm is $d\log_2 d+d$.
This suggests the following question for arbitrary sets.

\begin{problem}\label{prob:second-order}
Does the sequence
\[
 \frac{\log_2(2^{d^2}/E(d^2,d))-d\log_2 d}{d}
\]
converge as $d$ tends to infinity through powers of two?
\end{problem}

By \eqref{eq:first}, the lower and upper limits of this
sequence both lie in $[0,1]$.

Our second question concerns the rate at which the maximum
density approaches its limit. If $h$ is not a power of two,
then $p_h=(h-1)/h$ cannot equal $|Y|/2^m$ for any $Y\subseteq V_m$.
Consequently, $\sigma_m(a_h)<\rho(a_h)$ for every finite $m$,
although $\sigma_m(a_h)\to\rho(a_h)$ by
Proposition~\ref{prop:approx}.

For $h=3$, we have $a_3=1/2$ and $\rho(1/2)=2/3$.
For even $n\ge2$, Lemma~\ref{lem:pairs} gives
$M(n,n/2)/2^n\le2(n-1)/(3n-2)$. Combining this bound with
Lemma~\ref{lem:cyclic}, we obtain
\[
 \frac{2}{9n-6}\le \frac23-\frac{M(n,n/2)}{2^n}
 \le \frac{C}{\sqrt n}
\]
for some absolute constant $C$.

\begin{problem}\label{prob:density-gap}
What is the order of $\frac23-2^{-n}M(n,n/2)$ as $n$ tends
to infinity through even integers?
\end{problem}

\section*{Acknowledgment}

This work was supported by the National Natural Science
Foundation of China (Nos.~12471329 and~12061059), Fundamental Research Funds for the Central Universities (No. KYAJBRC26004536) and Hebei Provincial
Key Laboratory of Mathematical Theory and Analysis for Network and Data Science.

\section*{Declaration of competing interest}

The authors declare that they have no known competing financial interests or personal
relationships that could have appeared to influence the work reported in this paper.

\section*{Declaration of generative AI use}

The author used Artificial Intelligence (AI) to check the validity of mathematical arguments, identify relevant literature, and assist in the preparation and revision of the manuscript. The author independently verified all results and proofs and assumes full responsibility for the content of the paper.

\pdfbookmark[1]{References}{biblio}

\end{document}